\documentclass[11pt]{amsart}
\usepackage[T1]{fontenc}
\usepackage{lmodern,amssymb,microtype,needspace}
\usepackage[hidelinks]{hyperref}
\newtheorem{theorem}{Theorem}[section]
\newtheorem{proposition}[theorem]{Proposition}
\newtheorem{lemma}[theorem]{Lemma}
\newtheorem{corollary}[theorem]{Corollary}
\theoremstyle{remark}
\newtheorem{remark}[theorem]{Remark}
\newcommand{\Db}{\mathrm D^{\mathrm b}}
\newcommand{\HH}{\mathrm{HH}}
\newcommand{\Ku}{\mathcal K u}
\newcommand{\OO}{\mathcal O}
\newcommand{\C}{\mathbb C}
\newcommand{\Z}{\mathbb Z}
\DeclareMathOperator{\tr}{tr}
\newcommand{\doi}[1]{\href{https://doi.org/#1}{\nolinkurl{#1}}}
\title[The Hilbert square of a Gushel--Mukai category]{The categorical Hilbert square and the two double EPW sextics of a Gushel--Mukai fourfold}
\author{Lucas Li Bassi}
\address{ICERM, Brown University, 121 S. Main St., Providence, RI 02903, USA}
\email{lucas\_li\_bassi@icerm.brown.edu}
\urladdr{}
\date{\today}
\begin{document}
\raggedbottom

\begin{abstract}
Let $X$ be a smooth ordinary complex Gushel--Mukai fourfold. For each smooth double EPW sextic $Z$ associated with $X$, we construct an explicit untwisted Fourier--Mukai equivalence from $\Db(Z)$ to the categorical Hilbert square of the Kuznetsov component $\Ku(X)$. More generally, the construction applies to moduli spaces of stable objects in $\Ku(X)$ of any primitive algebraic Mukai class $v$ of square two, for every $v$-generic stability condition in the distinguished component. This leads us to ask whether the derived category of the double EPW cube is likewise equivalent to the categorical Hilbert cube of $\Ku(X)$. We show that the answer is negative for very general $X$.
\end{abstract}

\vspace*{-27pt}
\maketitle
\section{Introduction}

In \cite[Theorem~A]{KS}, Kemboi and Segal show that the derived category of the Fano variety of lines $F(Y)$ on a smooth cubic fourfold $Y$ is equivalent to the categorical Hilbert square of its Kuznetsov component $\Ku(Y)$. The natural way to extend this result to a Gushel--Mukai (GM) fourfold $X$ is to consider the two double EPW sextics associated with $X$. Indeed, Guo, Liu and Zhang show that, when $X$ is very general, both double EPW sextics arise as moduli spaces of stable objects in $\Ku(X)$ \cite[Theorem~1.1]{GLZ}. This suggests that each of them could play the role of $F(Y)$.

If both double EPW sextics play the role of $F(Y)$, their derived categories should in particular be equivalent. This was already asked by O'Grady \cite[\S1, p.~430]{OG}, and Kapustka and Kapustka constructed such an equivalence by deforming a vector bundle of rank eight \cite[Proposition~5.2]{KK}. In this paper we approach O'Grady's question from the geometry of the Gushel--Mukai fourfold $X$. For each smooth double EPW sextic $Z$ associated with a smooth ordinary complex Gushel--Mukai fourfold $X$, we construct an explicit untwisted Fourier--Mukai equivalence
\[
                    \Db(Z)\simeq\Ku(X)^{[2]}.
\]

For one of the two double EPW sextics, the moduli interpretation can be seen directly from the conics on $X$. Let $A\subset\bigwedge^3V_6$ be the Lagrangian associated with $X$. When $X$ is very general, its Hilbert scheme of conics maps onto the double EPW sextic $Z_1=\widetilde Y_{A^\perp}$, with general fibre isomorphic to $\mathbb P^1$ \cite[\S8.1]{GLZ}. If we choose a conic $C$ in the fibre over a general point $z\in Z_1$, the projection of $\OO_C(1)$ to $\Ku(X)$ depends, up to isomorphism, only on $z$ \cite[Theorem~8.2]{GLZ}. We denote the resulting stable object by $E_z$.

Let $v_1$ be the Mukai class of $E_z$, and let $v_2$ be the class of the stable objects parametrized by the other double EPW sextic, $Z_2=\widetilde Y_A$. The classes $v_1$ and $v_2$ have ranks $-2$ and $-4$, respectively, and generate a canonical sublattice of the algebraic Mukai lattice of $\Ku(X)$ \cite[Lemma~3.1]{GLZ}. With our convention $(v,w)=-\chi(v,w)$, their Mukai pairings are
\[
                  (v_1,v_1)=(v_2,v_2)=2,\qquad (v_1,v_2)=0.
\]
For very general $X$, either cover can be recovered as a moduli space for any stability condition in the distinguished component which is generic for the corresponding class \cite[Proposition~5.17]{PPZ}, \cite[Theorem~1.1]{GLZ}. When $X$ specializes, however, new walls may appear even if the cover remains smooth, and crossing a wall can change the birational model of the moduli space. To extend this description to every smooth cover, we therefore need to find a stability condition for which the moduli space recovers the given double EPW sextic together with its hyperplane polarization.

Let $h_i$ denote the pullback of the hyperplane class to $Z_i$. By comparing the polarized periods, we show that whenever $Z_i$ is smooth there is a Hodge isometry
\[
 v_i^\perp\xrightarrow{\ \sim\ }H^2(Z_i,\Z)
                 \qquad\text{taking }v_{3-i}\text{ to }h_i.
\]
This suggests choosing a stability condition for which the real and imaginary parts of the central charge span the plane $\Pi_X=\langle v_1,v_2\rangle_{\mathbb R}$ under the Mukai pairing \cite[Theorem~1.4 and proof of Lemma~4.17]{PPZ}. With this choice, a strictly semistable object of class $v_i$ would give a wall divisor orthogonal to $h_i$, which is impossible since $h_i$ is ample. We write $M_{\sigma,i}=M_\sigma(\Ku(X),v_i)$ for the moduli space with a chosen lift of the phase of $v_i$.

\Needspace{7\baselineskip}
\begin{theorem}\label{thm:uniform-moduli}
Let $Z_i$ be a smooth double EPW sextic associated with a smooth ordinary complex Gushel--Mukai fourfold $X$.

\textup{(i)} Every $\tau\in\operatorname{Stab}^{\dagger}(\Ku(X))$ with charge plane $\Pi_X$ is $v_i$-generic. After choosing a lift of the phase of $v_i$, there is a polarized isomorphism
\[
       \bigl(M_{\tau,i},\,\pm\theta_{v_i}(v_{3-i})\bigr)
                      \simeq (Z_i,h_i),
\]
where $\theta_{v_i}$ is the Mukai isometry and the sign is chosen so that the class is ample.

\textup{(ii)} Let $\tau$ be as in \textup{(i)} and let $\sigma\in\operatorname{Stab}^{\dagger}(\Ku(X))$ be any $v_i$-generic stability condition. Under the identification $Z_i\simeq M_{\tau,i}$, there are untwisted Fourier--Mukai equivalences
\[
        \Db(Z_i) \xrightarrow[\sim]{\,G_{\tau,i}\,}
        \Ku(X)^{[2]}
        \xleftarrow[\sim]{\,G_{\sigma,i}\,} \Db(M_{\sigma,i}) .
\]
\end{theorem}

The plane $\Pi_X$ is the same for the two Mukai classes. When both covers are smooth, we can therefore choose a single stability condition for the two moduli spaces and compare their derived categories through $\Ku(X)^{[2]}$.

\begin{corollary}\label{cor:common-stability}
Suppose that both double EPW sextics associated with $X$ are smooth. There is a stability condition $\sigma\in\operatorname{Stab}^{\dagger}(\Ku(X))$, generic for both $v_1$ and $v_2$, which gives polarized isomorphisms $M_{\sigma,i}\simeq Z_i$ after a choice of phase lift for each $v_i$. In particular, there is an untwisted Fourier--Mukai equivalence
\[
     \Psi=G_{\sigma,1}^{-1}\circ G_{\sigma,2}\colon
                      \Db(Z_2)\xrightarrow{\sim}\Db(Z_1).
\]
\end{corollary}

We would like to understand how the equivalence of Corollary~\ref{cor:common-stability} compares with the one constructed in \cite[Proposition~5.2]{KK}. For this purpose, we describe the images of the ideals of points under $G_{\sigma,1}$ and $G_{\sigma,2}$. If $z$ represents a stable object $E_z$, its external square $E_z\boxtimes E_z$, endowed with the action exchanging the two factors, is an object of
\[
            \Ku(X)^{[2]}=(\Ku(X)\otimes\Ku(X))^{\mathfrak S_2}.
\]
These external squares give a family on the moduli stack. To obtain a kernel on the moduli space itself, we fix a reference object and use its determinant of cohomology with the universal family to normalize the external square. This construction applies to every primitive algebraic Mukai class of square two in $\Ku(X)$.

\begin{theorem}\label{thm:ideal-factor}
Let $X$ be a smooth ordinary complex Gushel--Mukai fourfold and let $v$ be a primitive algebraic Mukai class of square two in $\Ku(X)$. Fix a $v$-generic $\sigma\in\operatorname{Stab}^{\dagger}(\Ku(X))$ and a lift of the phase of $v$. Put $M=M_\sigma(\Ku(X),v)$ and choose $z_0\in M$.

For each closed point $z\in M$, write $I_z$ for its ideal and $E_z$ for the stable object it represents. There is an untwisted Fourier--Mukai equivalence
\[
 \begin{aligned}
   G_{\sigma,v}\colon \Db(M) &\xrightarrow{\sim} \Ku(X)^{[2]}\\
                         I_z &\longmapsto B_z
       := (E_z\boxtimes E_z)\otimes\det R\operatorname{Hom}(E_{z_0},E_z).
 \end{aligned}
\]
Here $E_z\boxtimes E_z$ carries the exchange action.

The same normalization applied to the external square of the universal object on the moduli stack gives, by descent, a kernel on $M\times X^2$. Its Fourier--Mukai functor $F$ satisfies
\[
                   F\simeq G_{\sigma,v}\circ\Phi_{I_{\Delta_M}}
\]
at the level of kernels, where $I_{\Delta_M}$ is the ideal of the diagonal in $M\times M$.
\end{theorem}

The description of $G_{\sigma,v}(I_z)$ allows us to distinguish the two equivalences on some Gushel--Mukai fourfolds of discriminant twenty. For a suitable choice of $X$ and $\sigma$, we find a point $x\in Z_2$ for which
\[
                  \dim\operatorname{Ext}^2(I_y,\Psi I_x)
\]
varies as $y$ moves in $Z_1$. If the kernel of $\Psi$ were a vector bundle in degree zero, this dimension would be constant. In particular, $\Psi$ differs from the equivalence defined by the rank-eight bundle of Kapustka and Kapustka (Theorem~\ref{thm:distinct-kernel}). By fixing $y$ and studying $\operatorname{Hom}(I_x,\Psi^{-1}I_y)$ as $x$ varies, we obtain the same obstruction for every choice of the two phase lifts at this stability condition, with the reference objects and the correction transported by the corresponding shifts (Corollary~\ref{cor:all-phase-lifts}).

The role played by conics in the construction of the double EPW sextic suggests a further question. For a very general Gushel--Mukai fourfold $X$, the Hilbert scheme of twisted cubics on $X$ maps to the double EPW cube $\widetilde C_X$, again with general fibre isomorphic to $\mathbb P^1$. Moreover, $\widetilde C_X$ is a moduli space of stable objects of class $v_1+v_2$ in $\Ku(X)$ \cite[Corollary~1.3]{KKM}, \cite[Theorem~5.5 and \S5.2]{FGLZ}. The natural analogue of Theorem~\ref{thm:uniform-moduli} would therefore be an equivalence between $\Db(\widetilde C_X)$ and the categorical Hilbert cube $\Ku(X)^{[3]}$.

One might first try to construct such an equivalence by taking the external cube of the stable object represented by a point of $\widetilde C_X$. The Ext groups between the resulting objects already rule out an analogue of the formula for point ideals in Theorem~\ref{thm:ideal-factor} (Remark~\ref{rem:higher-external-powers}). To decide whether an equivalence could nevertheless be obtained by a different construction, we specialize to Gushel--Mukai fourfolds with an associated K3 surface $S$. On such a fibre the derived McKay correspondence identifies $\Ku(X)^{[n]}$ with $\Db(S^{[n]})$ \cite[Corollary~1.3]{BKR}, \cite[Theorem~5.1]{Hai}, so we can compare the integral Hodge lattices of two hyperk\"ahler varieties.

\begin{theorem}\label{thm:higher-odd}
Let $X$ be a very general ordinary complex Gushel--Mukai fourfold. Then
\[
                    \Db(\widetilde C_X)\not\simeq\Ku(X)^{[3]} .
\]
More generally, let $v=av_1+bv_2$ with $a,b$ coprime and odd, and put $n=1+a^2+b^2$. For every $v$-generic stability condition $\sigma$ in the distinguished component,
\[
                    \Db(M_\sigma(\Ku(X),v))\not\simeq\Ku(X)^{[n]} .
\]
\end{theorem}

For a primitive class $av_1+bv_2$, the Hilbert order $n=1+a^2+b^2$ is odd precisely when both coefficients are odd. The distinction between odd and even orders can already be seen on a single Gushel--Mukai fourfold of discriminant twenty with an associated K3 surface $S$ of Picard rank one. For the class $v_1+v_2$, the algebraic parts of the integral Beckmann lattices of the moduli space and of $S^{[3]}$ have absolute discriminants $20$ and $80$, respectively. Since a derived equivalence would induce an integral Hodge isometry of these lattices \cite[Theorem~9.2]{Bec}, the two varieties cannot be derived equivalent. On the same fourfold, the moduli space of class $v_1+2v_2$ is derived equivalent to $S^{[6]}$ \cite[Theorem~1.5]{Zh}. The obstruction to the existence of a universal object has order two in the first case and vanishes in the second. Whether the equivalence in Hilbert order six persists for a very general $X$ remains open.

For the double EPW cube, the Brauer class of the moduli gerbe also has a geometric interpretation in terms of twisted cubics. Over the function field $\C(\widetilde C_X)$, the generic fibre of the twisted-cubic map is birational to a conic whose Brauer class is the restriction of the class of the moduli gerbe. For very general $X$, this conic has index two. In particular, the twisted-cubic map has no rational section (Proposition~\ref{higher-prop:conic}).

In Section~\ref{sec:dual-moduli} we recover each smooth double EPW sextic with its hyperplane polarization, and in Section~\ref{sec:uniform-moduli} we construct the Fourier--Mukai equivalence for a primitive Mukai class of square two. In Sections~\ref{sec:ideals} and~\ref{sec:comparison} we determine the images of the ideals of points and use them to compare our equivalence with the rank-eight transform. In Section~\ref{sec:higher-powers} we study higher Hilbert powers and the Brauer class of the conic over the double EPW cube.

\section*{Acknowledgements}
I am grateful to Kimoi Kemboi, whose AGNES talk at Brown University on joint work with Ed Segal~\cite{KS} inspired this paper. I thank Ziqi Liu for suggesting the extension of Lemma~\ref{lem:repair-cy} to $\mathbb P^n$-objects.

This material is based upon work supported by the National Science Foundation under Grant No. DMS-2424556 while the author was in residence at the Institute for Computational and Experimental Research in Mathematics in Providence, RI, during the \emph{Computations on K3 Surfaces and Related Varieties} semester program.

\subsection*{AI disclosure}
I developed the mathematical ideas of this paper independently of any AI assistance. I used OpenAI's Codex to work out and check some of the computations in the proofs, including the calculation of the projectors in Lemma~\ref{lem:repair-cy} and the intersection number in the proof of Theorem~\ref{thm:distinct-kernel}. I also used it to check references, draft and revise the manuscript, and look for gaps in the arguments. I have independently verified the mathematical content of the paper and take full responsibility for its contents, including any remaining errors.

\section{The two double covers as moduli spaces}\label{sec:dual-moduli}

To recover a smooth double EPW sextic as a polarized moduli space, we first determine which Mukai class corresponds to its hyperplane polarization. The ampleness of this polarization then allows us to exclude walls for the corresponding Mukai vector when the charge plane is spanned by $v_1$ and $v_2$. In particular, when both covers are smooth, a single stability condition recovers both.
\par\addvspace{2\baselineskip}

Let $X$ be a smooth ordinary complex GM fourfold. We use the Mukai pairing $(x,y)=-\chi(x,y)$ on algebraic classes. For a $v_i$-generic stability condition $\sigma$ in the distinguished component, the Mukai isometry identifies $v_i^\perp$ with $H^2(M_{\sigma,i},\Z)$ \cite[Theorem~1.5(3)]{PPZ}. To compare the moduli space with the cover $Z_i$, we seek an isometry from $v_i^\perp$ to $H^2(Z_i,\Z)$ which takes the other distinguished class $v_{3-i}$ to the pullback $h_i$ of the hyperplane class.

Passing from a cover to its dual exchanges the two distinguished elements of the discriminant group of the primitive lattice \cite[Theorem~1.1]{OG}. We therefore specialize the polarized period of each cover separately, starting from its moduli description on a very general fibre. For the dual cover $Z_1=\widetilde Y_{A^\perp}$, the diagram relating conics to stable objects also extends to a general GM fourfold \cite[Appendix~A.3]{FGLZ}.

\begin{proposition}\label{prop:special-moduli}
For each $i\in\{1,2\}$ such that $Z_i$ is smooth, there is an integral Hodge isometry
\begin{equation}\label{eq:special-marking}
  \iota_i\colon v_i^\perp\xrightarrow{\ \sim\ } H^2(Z_i,\Z),
  \qquad \iota_i(v_{3-i})=h_i .
\end{equation}
\end{proposition}

\begin{proof}
For $i=2$, the required isometry is the negative of the one in \cite[(4) and Remark~4.2]{Per}, where $\lambda_j=-v_j$. We give a specialization argument which applies to both covers. Fix $i$ and let $S$ be a small analytic ball about $X$ in the base of a versal family of ordinary GM fourfolds. The GM family determines a family of Lagrangians $A_s$ by \cite[Proposition~4.1]{DKmod}. After trivializing $V_6$ locally, we pull back the family of double EPW sextics constructed in \cite[Proposition~3.1]{OGcovers} along $s\mapsto A_s^\perp$ for $i=1$ and along $s\mapsto A_s$ for $i=2$. Since the central fibre $Z_i$ is smooth, we may shrink $S$ to obtain a smooth proper family $\pi_i\colon\mathcal Z_i\to S$. The classes $v_1,v_2$ give sections of the Mukai local system \cite[proof of Theorem~1.7]{PPZ}, and the hyperplane class gives a section $h_i$ of $R^2\pi_{i*}\Z$.

At a very general point $s\in S$, the moduli space of class $v_{1,s}$ is isomorphic to the dual cover and the moduli space of class $v_{2,s}$ to the original cover \cite[Theorem~1.1(1),(2)]{GLZ}. For our choice of $i$, the Mukai isometry of \cite[Theorem~1.5(3)]{PPZ} consequently gives a Hodge isometry from $v_{i,s}^\perp$ to $H^2(\mathcal Z_{i,s},\Z)$. Since the algebraic parts of these lattices have rank one and the classes $v_{3-i,s}$ and $h_{i,s}$ are primitive of square two, we may choose the sign of the isometry so that it takes $v_{3-i,s}$ to $h_{i,s}$.

We use one such fibre to mark the pairs of local systems $(v_i^\perp,v_{3-i})$ and $(R^2\pi_{i*}\Z,h_i)$ over $S$ by a common lattice $L$ with distinguished vector $p$. The two period maps take values in the period domain of $p^\perp$ modulo the stabilizer of $p$ in $\mathrm O(L)$. By the fibrewise comparison they agree in this quotient at every very general point of $S$. These points are dense and the quotient is Hausdorff, so the periods agree at the central point as well. It follows that an integral isometry of $L$ fixing $p$ takes one Hodge line at $X$ to the other, which gives the asserted isometry under the chosen markings.
\end{proof}

Fix a smooth cover $(Z,h)=(Z_i,h_i)$ and put $v=v_i$, $u=v_{3-i}$. For a $v$-generic stability condition $\sigma$ in the distinguished component, the moduli space $M=M_{\sigma,i}$ is a projective fourfold of $\mathrm{K3}^{[2]}$-type \cite[Theorem~1.5]{PPZ}. We now have two Hodge isometries
\[
 H^2(M,\Z)\xleftarrow{\ \theta_v\ }v^\perp\xrightarrow{\ \iota_i\ }H^2(Z,\Z).
\]
Here $\iota_i$ is the isometry of Proposition~\ref{prop:special-moduli}. We shall use either $\iota_i$ or its negative and write $\iota$ for this choice, so that $\iota(u)=\pm h$.

For a projective K3 surface, moduli spaces for different generic stability conditions are birational by the wall-crossing result of \cite[Theorem~1.1(a)]{BM}. In our setting, to prove that $M$ and $Z$ are birational we choose the sign of $\iota$ so that $\iota\circ\theta_v^{-1}$ preserves orientation. The discriminant group has order two, so every orientation-preserving isometry of the $\mathrm{K3}^{[2]}$ lattice is a monodromy operator \cite[Lemma~9.2]{Mk}. Comparison with a parallel transport operator from $M$ to $Z$ shows that $\iota\circ\theta_v^{-1}$ is itself a parallel transport operator. The global Torelli Theorem \cite[Theorem~1.3]{Mk} now gives the birationality of $M$ and $Z$, and \cite[Theorem~1.2]{MSYZ} gives an equivalence of their untwisted derived categories.

To recover the hyperplane polarization as well, we return to the plane $\Pi_X$. When the canonical quadric of $X$ is smooth, the stability conditions of \cite[Theorem~4.12 and Lemma~4.17]{PPZ} have this charge plane. For any smooth cover $Z$, the ampleness of $h$ excludes algebraic roots in $\Pi_X^\perp$. A suitably oriented charge with plane $\Pi_X$ therefore lifts to the distinguished component by \cite[Theorem~1.4]{PPZ}. If an object of class $v$ were strictly semistable on this plane, the class $w$ of a stable factor would give a wall class $2w-v$ in $v^\perp$ orthogonal to $u$. Since $\iota(u)=\pm h$, its image would then be a wall class perpendicular to the ample class $h$ on $Z$.

\begin{proposition}\label{prop:polarized-chamber}
Any stability condition in the distinguished component whose charge plane is $\langle v,u\rangle_{\mathbb R}$ is $v$-generic, and its moduli space of class $v$ is isomorphic to $(Z,h)$ as a polarized variety.
\end{proposition}

\begin{proof}
Fix a stability condition $\sigma$ as in the statement. After acting by the universal cover of $\mathrm{GL}_2^+(\mathbb R)$, we may write its central charge as
\[
        Z_\sigma(t)=-\tfrac12(v,t)\,\mathord\pm\,\mathrm i(u,t),
\]
where the sign is determined by the orientation of the charge plane. This action reparametrizes phases and preserves the semistable objects.

Suppose that a semistable object of class $v$ has a proper stable factor of class $w$. As in the proof of \cite[Proposition~5.9]{ZLiu}, we use the fact that the charges of its stable factors are negative real numbers whose sum is $Z_\sigma(v)=-1$. We obtain $(u,w)=0$ and $0<(v,w)<2$, so the integrality of the Mukai pairing gives $(v,w)=1$. The orthogonal complement of the positive charge plane is negative definite in the algebraic Mukai lattice, so $w^2\leq1/2$. Since stability and Serre duality give $w^2\geq-2$ and the Mukai lattice is even, we obtain $w^2\in\{-2,0\}$. The integral class $2w-v$ in $v^\perp$ is perpendicular to $u$ and has square $-10$ or $-2$. It is primitive since neither $10$ nor $2$ is divisible by the square of an integer greater than one. Its pairings with $v^\perp$ are even, and the discriminant group of $v^\perp$ has order two, so its divisibility is two. Since $\iota$ takes $u$ to $\pm h$, the resulting class is perpendicular to $h$, contrary to the ample cone criterion \cite[Theorem~5.1]{DM}.

The moduli space $M=M_\sigma(\Ku(X),v)$ is projective by \cite[Theorem~1.5]{PPZ}. To identify its polarization, write $Z_\sigma(t)=(\Omega_\sigma,t)$. The determinant construction \cite[Definition~5.4]{BMpos} gives a divisor on the line spanned by $\theta_v(w_\sigma)$, where
\[
       w_\sigma=\operatorname{Im}\!\left(-\frac{\Omega_\sigma}{Z_\sigma(v)}\right).
\]
Changing the oriented basis of the charge plane rescales $w_\sigma$ by a positive real number. In the normalization above, $Z_\sigma(v)=-1$ and $\Omega_\sigma=-v/2\pm\mathrm i u$, so $w_\sigma=\pm u$. The positivity lemma identifies the nef ray on the line $\mathbb R\theta_v(u)$ \cite[Theorem~1.1]{BMpos}, \cite[Theorem~21.25]{BLMNPS}, as in the polarization calculation of \cite[proof of Theorem~1.7]{PPZ}.

The primitive generator $\ell$ of this ray has square two. If $\ell$ lay on a wall of the ample cone of $M$, $\iota\circ\theta_v^{-1}$ would carry the corresponding wall class to one perpendicular to $h$. Since $h$ is ample, this rules out such a wall and $\ell$ is ample as well. We can now choose the sign of $\iota$ so that $\iota\circ\theta_v^{-1}$ takes $\ell$ to $h$. The resulting Hodge isometry preserves the positive orientation and is therefore a parallel transport operator by the monodromy criterion of \cite[Lemma~9.2]{Mk}. The polarized form of the global Torelli Theorem gives the asserted isomorphism.
\end{proof}

When both covers are smooth, a common stability condition also appears in \cite[Theorem~5.10 and Remark~5.12]{ZLiu} for a Kuznetsov component admitting an equivariant realization on a K3 surface of Picard rank one in a Bridgeland--Enriques family of degree $2t$, $t\geq10$. In that setting, each moduli space is isomorphic to one of the two covers, and its polarization is given by the other Mukai class. For a strongly smooth GM surface $S$, the analogous description uses semistable objects in $\Db(S)$. Their moduli spaces recover the dual cover and, when $S$ contains neither lines nor elliptic quintics, the original cover as well \cite[Theorem~1.1 and Proposition~1.2]{LZ}.

\section{An equivalence from the moduli space of stable objects}\label{sec:uniform-moduli}

To construct the equivalence with the categorical Hilbert square, we start from the stable object parametrized by a point of the moduli space and take its external square. This construction works for every primitive algebraic Mukai class of square two, including the two classes $v_1$ and $v_2$ associated with the smooth covers in Section~\ref{sec:dual-moduli}. To see the difficulty in obtaining an equivalence in this way, consider two distinct points $w,z$ of the moduli space $M$. Their point sheaves are orthogonal, whereas the normalized squares of the corresponding stable objects have a one-dimensional $\operatorname{Ext}^2$ between them. We determine how this additional morphism enters the adjunction kernel and apply Lemma~\ref{lem:repair-cy} to the $\mathbb P^2$-object $\OO_M$ to construct the required equivalence.
\par\addvspace{2\baselineskip}

Let $X$ be a smooth ordinary complex GM fourfold and put $\mathcal C=\Ku(X)$ and $\mathcal B=\mathcal C^{[2]}$. Fix a lift of the phase of $v$ in the definition of the moduli space $M=M_\sigma(\mathcal C,v)$, and choose a reference point $z_0\in M$ with corresponding object $E_0$. For each point $z\in M$, denote by $E_z$ the object that it represents and by $B_z$ the external square $E_z\boxtimes E_z$, equipped with its exchange action and tensored by $\det R\operatorname{Hom}(E_0,E_z)$.

\begin{theorem}\label{thm:square-two}
Let $v$ be a primitive algebraic Mukai class of square two in $\Ku(X)$ and let $\sigma\in\operatorname{Stab}^{\dagger}(\Ku(X))$ be $v$-generic. There is an untwisted Fourier--Mukai equivalence
\[
 G_{\sigma,v}\colon\Db(M_\sigma(\Ku(X),v))\xrightarrow{\ \sim\ }\Ku(X)^{[2]}
\]
such that $G_{\sigma,v}(I_z)\simeq B_z$ for every closed point $z$ of the moduli space.
\end{theorem}

We construct $G_{\sigma,v}$ in this section and identify the images of the point ideals in Section~\ref{sec:ideals}. For $v=v_i$ we retain the notation $G_{\sigma,i}$ of the introduction.

\subsection{The normalized square and its adjunction kernel}

For $v$ and $\sigma$ as in Theorem~\ref{thm:square-two}, $M$ is a nonempty projective fourfold of $\mathrm{K3}^{[2]}$ type \cite[Theorem~1.5(1),(2)]{PPZ}. Since every semistable object of the chosen class and phase is stable, the moduli stack $\mathfrak M$ is a $\mathbb G_m$-gerbe over $M$ \cite[Theorem~21.24(2)]{BLMNPS}.

Let $\mathcal E$ be the universal family on $X\times\mathfrak M$, with projections $p_X$ to $X$ and $p$ to $\mathfrak M$. The determinant line
\[
 D=\det Rp_*R\mathcal Hom(p_X^*E_0,\mathcal E)
\]
has scalar weight $\chi(E_0,E_z)=-(v,v)=-2$. Since the external square of $\mathcal E$ over $\mathfrak M$ has weight two, tensoring it with the pullback of $D$ gives a perfect complex of weight zero. By \cite[Proposition~5.7]{BSgerbes}, this complex descends, together with its exchange linearization, to $X^2\times M$. On every fibre, the right projections onto $\mathcal C$ in the two factors of $X^2$ fix the normalized square. The cones of their counits therefore vanish on every fibre and hence on the whole family. The descended kernel defines a Fourier--Mukai functor $F\colon\Db(M)\to\mathcal B$ with $F(\mathcal O_z)=B_z$. Denote its right adjoint by $R$.

\begin{lemma}\label{lem:box-unit}
The kernel of $RF$ is isomorphic to
\[
              \mathcal O_{\Delta_M}\oplus\mathcal O_{M\times M}[2],
\]
with adjunction unit the inclusion of the first summand.
\end{lemma}

\begin{proof}
We compute the cone of the adjunction unit on each fibre, first away from the diagonal and then along it. Choose a trivialization of $\omega_M$. By adjunction and base change, the derived fibre of the unit at $(z,w)$ is the map
\[
 R\operatorname{Hom}(\mathcal O_w,\mathcal O_z)[4]
 \longrightarrow R\operatorname{Hom}_{\mathcal B}(B_w,B_z)[4]
\]
induced by $F$. Indeed, restriction to $\{z\}\times M$ evaluates each kernel on $\mathcal O_z$. With our trivialization of $\omega_M$, the derived fibre at $w$ is computed by $R\operatorname{Hom}(\mathcal O_w,-)[4]$, and adjunction gives the displayed map.

Suppose first that $w\ne z$. Since $E_w$ and $E_z$ are stable of the same phase, Calabi--Yau duality in dimension two gives $\operatorname{Ext}^i(E_w,E_z)=0$ for $i\ne1$. The Euler pairing gives $\dim\operatorname{Ext}^1(E_w,E_z)=2$. By the symmetric K\"unneth formula \cite[Lemma~2.2 and Remark~2.3]{KrugSym}, morphisms between the equivariant squares are the invariants in the graded tensor square of this Ext space. The exchange of two degree-one elements introduces a minus sign, so
$\operatorname{Ext}^*(B_w,B_z)$ is concentrated in degree two, where
it is the line
\[
 \bigwedge^2\operatorname{Ext}^1(E_w,E_z)\otimes D_w^\vee\otimes D_z .
\]
The scalar weights cancel, so this line is independent of the local lifts to the gerbe.

On the diagonal put $V=\operatorname{Ext}^1(E_z,E_z)=T_zM$. Fix a
generator $t$ of $\operatorname{Ext}^2(E_z,E_z)$. Serre duality
identifies the Yoneda product of $u,v'\in V$ with
$\omega(u,v')t$ for a nondegenerate alternating form $\omega$.
The Kodaira--Spencer map of the family $B$ sends $u$ to
$u\otimes1+1\otimes u$. Indeed, both factors deform by $u$, and the
determinant line is trivial over the dual numbers. Since
$\operatorname{Ext}^*(\mathcal O_z,\mathcal O_z)=\bigwedge^* V$,
multiplication determines the entire map. In degree two it sends
$u\wedge v'$ to
\[
 u\otimes v'-v'\otimes u
       +\omega(u,v')(t\otimes1+1\otimes t).
\]
This map is injective with one-dimensional cokernel. In degree three, the $V\otimes t$ component of the image of $u\wedge v'\wedge w'$ is $\omega(u,v')w'-\omega(u,w')v'+\omega(v',w')u$, and exchange determines the other component. This gives the contraction isomorphism $\bigwedge^3 V\to V$ defined by $\omega$. Multiplying by a fourth vector gives twice the Pfaffian in $\mathbb C(t\otimes t)$, so the map in degree four is also an isomorphism. The maps in degrees zero and one are isomorphisms by construction.

The cone of the unit is consequently perfect with a one-dimensional
derived fibre concentrated in degree $-2$ at every point of $M^2$.
It is $J[2]$ for a line bundle $J$. On $M\times\{z_0\}$ away
from $(z_0,z_0)$ the preceding exterior power is
$\det\operatorname{Ext}^1(E_0,E_z)$ times $D_z$, up to a constant
line. These two lines are dual by the definition of $D$ and
cohomology and base change. On $\{z_0\}\times M$ the same conclusion
follows by Serre duality. Both restrictions extend trivially across the
omitted point. Since $\operatorname{Pic}^0(M)=0$, the see-saw principle
now gives $J\simeq\mathcal O_{M^2}$. The connecting morphism belongs to
$\operatorname{Ext}^{-1}_{M^2}(\mathcal O_{M^2},\mathcal O_{\Delta_M})=0$.
This splits the triangle of kernels with the asserted unit.
\end{proof}

\subsection{Correcting the functor}

For a family over $M$, the criterion of \cite[Theorem~1.1]{KrugSym} gives full faithfulness of the $n$-fold external product for $n\geq\dim M$ when the Ext groups between the fibres are concentrated in degrees zero and one with the prescribed dimensions. Here $M$ has dimension four, $\operatorname{Ext}^2(E_z,E_z)=\C$, and we take the external square. The calculation for distinct points $w,z\in M$ in Lemma~\ref{lem:box-unit} explains the failure of full faithfulness in this case.

The extra summand in the adjunction kernel acts by $E\mapsto R\Gamma(M,E)\otimes\OO_M[2]$, so the unit is already an isomorphism on $\OO_M^\perp$. To see what the correction should do to $\OO_M$, consider the ideal sequence of the diagonal. Evaluating the corresponding triangle of functors on $\OO_M$ gives the map $R\Gamma(M,\OO_M)\otimes\OO_M\to\OO_M$, which is the identity on its degree-zero summand. Its fibre is therefore
\[
 \Phi_{I_{\Delta_M}}(\OO_M)\simeq\OO_M[-2]\oplus\OO_M[-4].
\]
If $F$ factors through this ideal transform by an equivalence, then $F(\OO_M)$ must be the sum of the same two shifts of a single object $P$. To recover the two summands we use that $\OO_M$ is a $\mathbb P^2$-object in the sense of \cite[Definition~1.1]{HT}. The argument works more generally for a $\mathbb P^n$-object, including one in a twisted derived category.

We start, as in \cite[Definition~4.1 and Proposition~4.3]{ZLiuQE}, from a splitting of the adjunction kernel in which the unit is the inclusion of the identity summand. In the quasi-Enriques setting the complementary summand is the Serre functor of the source shifted by $[-2]$, and the splitting makes the functor spherical. Here the complementary summands come from evaluation at a single object, and we use them to construct an equivalence.

\Needspace{5\baselineskip}
\begin{lemma}\label{lem:repair-cy}
Let $n\geq2$ and let $\mathcal A,\mathcal B$ be smooth, proper,
idempotent-complete $\C$-linear enhanced triangulated categories whose
Serre functors are isomorphic to $[2n]$ as exact functors. Suppose that $\mathcal B$ is indecomposable.
Let $Q\in\mathcal A$ be a $\mathbb P^n$-object, so that
$\operatorname{Ext}^*(Q,Q)=\C[h]/(h^{n+1})$ with $|h|=2$. Write
$V=R\operatorname{Hom}(Q,-)$, $U=V(-)\otimes Q$, and let $J_Q$ be
the fibre of the evaluation $U\to\mathrm{id}_{\mathcal A}$.
An exact enhanced functor $F\colon\mathcal A\to\mathcal B$ with adjoints
factors as $F\simeq GJ_Q$ for an enhanced equivalence
$G\colon\mathcal A\xrightarrow{\sim}\mathcal B$ if and only if its
adjunction kernel splits as
\[
 F^RF\simeq\mathrm{id}_{\mathcal A}\oplus
                   \bigoplus_{j=1}^{n-1}U[2j]
\]
with unit the inclusion of the first summand. Given such a splitting,
there is an object $P\in\mathcal B$ and a morphism of kernels
$F\to V(-)\otimes P$ whose cone is an equivalence $G$ satisfying $F\simeq GJ_Q$ and $GQ\simeq P$.
\end{lemma}

\begin{proof}
We first compute $J_Q^RJ_Q$ to obtain the necessary condition on the adjunction kernel. For the converse, we will use the given splitting to decompose $FQ$ into shifts of a single object $P$. The projection onto one of these summands will then give the morphism of kernels whose cone defines $G$.

By Serre duality $U^R=U[2n]$, and
composing the two-term kernels gives the total complex
$U\to\mathrm{id}_{\mathcal A}\oplus U^RU\to U^R$, with the middle term
in degree zero. Put $H=\operatorname{Ext}^*(Q,Q)$ and normalize the
trace by $\tr(h^n)=1$. Splitting $R\operatorname{Hom}(Q,Q)$ as a
complex of vector spaces gives $U^RU\simeq\bigoplus_{i=0}^n U[2n-2i]$.
In the first arrow the component to $i=n$ is the identity up to sign,
since coevaluation pairs $h^n$ with $1$. In the second arrow the
component from $i=0$ is the identity up to sign by evaluation at $1$.
Cancelling these pairs gives the asserted direct sum.
The degree-zero kernel maps $\mathrm{id}_{\mathcal A}\to U[t]$ form
$\operatorname{Ext}^{t-2n}(Q,Q)$ by the adjunction
$V\dashv(-)\otimes Q[2n]$ and the enriched Yoneda lemma. Thus the
unit is $(u,0)$ for an endomorphism $u$ of $\mathrm{id}_{\mathcal A}$.
The triangle identity makes $J_Q(u_a)$ a split monomorphism, hence an
isomorphism by finite-dimensionality of endomorphism rings. Moreover,
$J_Qa=0$ implies $a\simeq V(a)\otimes Q$. Applying $V$ and comparing
total cohomology dimensions gives $V(a)=0$ and then $a=0$.
Thus $J_Q$ is conservative, $u$ is invertible, and a change of
identification gives the stated unit. This proves necessity.

\smallskip\noindent\emph{The endomorphisms of $FQ$.}
Assume now the splitting for $F$. Put $L=FQ$, $g=F(h)$, and
$A=\operatorname{End}^*(L)$. By adjunction, the given description of the unit identifies $H$ with the subalgebra of $A$ generated by $g$. Naturality of the splitting
identifies the graded $H$-bimodules
\[
 A\simeq H\oplus\bigoplus_{j=1}^{n-1}(H\otimes H)[2j].
\]
Indeed, postcomposition by $g$ acts through $F^RF(h)$ on the first
tensor factor, and precomposition acts by $h$ on the second.
All degrees occurring in $A$ are even. Its Serre trace therefore makes the underlying ungraded algebra symmetric, and we can determine the summands of $L$ by studying the semisimple quotient of $A$.

The degree-zero centralizer of $g$ consists of scalars. In the
$j$th tensor summand an element of degree zero commuting with $g$
would give a polynomial of ordinary degree $j$ annihilated by $x-y$
in $\C[x,y]/(x^{n+1},y^{n+1})$. Since $j+1\leq n$, the product
has degree below either truncation relation. The grading action of
$\C^\times$ fixes every primitive central idempotent, since their set
is finite. Hence these idempotents have degree zero and $A$ has just
one block.

To determine the simple $A$-modules, consider the stable categories of finite-dimensional ungraded modules
over $H$ and $A$, in which morphisms are taken modulo maps through
projectives. Both algebras are symmetric, so short exact sequences give
triangles \cite[Ch.~I, \S2]{Hap}. Induction $I=A\otimes_H-$ and
restriction $R$ are exact and preserve projectives by the bimodule
splitting. They are biadjoint since $A$ is finite free on the left
over $H$ and symmetry identifies $\operatorname{Hom}_H({}_HA,H)$
with $A$ as an $(A,H)$-bimodule. The unit $\mathrm{id}\to RI$ is a
stable isomorphism, since every tensor summand contributes a free
$H$-module. Thus $I$ is fully faithful in the stable categories. For an $A$-module $N$ the cone of the counit $IRN\to N$ lies in
$\ker R$, since the unit of $I\dashv R$ is a stable isomorphism.
Biadjunction identifies $\ker R$ with both orthogonals of the image of
$I$, so the counit triangle splits and gives an orthogonal decomposition.

The stable category of $A$ is nonzero because it contains that of $H$.
A projective simple over a symmetric algebra is injective and forms a
semisimple block, so every simple $A$-module is nonprojective. Each simple has stable endomorphism ring $\C$ and hence belongs to one factor of the decomposition. The graph joining simples with a nonzero
$\operatorname{Ext}^1$ in either direction is connected, since its
components are the blocks of $A$. Such an extension gives a nonzero
stable morphism to a shift. Hence all simples lie in one factor, and
every module lies there by its composition series. It follows that
$I$ and $R$ are inverse stable equivalences.

Write $l=n+1$. The indecomposable nonprojective $H$-modules are
$H/(h^i)$ for $1\leq i<l$. The space of stable morphisms from
$H/(h^i)$ to $H/(h^j)$ has dimension
$\min(i,j)-\max(0,i+j-l)>0$, since maps through a free module have
images of $1$ in $h^{l-i}(H/(h^j))$. Two distinct simple $A$-modules
would have zero morphisms between them. Hence $A$ has a unique simple
module $W$. If its projective cover has length $s$, the Grothendieck
group of the stable category is $\Z/s\Z$, obtained by imposing the
projective relation on $\Z[W]$. For $H$ this group is $\Z/l\Z$, so
$s=l$. The regular $A$-module contains $\dim W$ copies of the
projective cover and therefore
\[
 (\dim W)^2(n+1)=\dim A=(n+1)+(n-1)(n+1)^2=n^2(n+1).
\]
Thus $A/\operatorname{rad}A\simeq\operatorname{End}_{\C}(W)$ with
$\dim W=n$. The restriction of $W$ to $H$ is stably indecomposable
and has dimension less than $l$, so it has no projective summand.
Consequently the image $\bar g$ of $g$ on $W$ is a single Jordan block.

\smallskip\noindent\emph{The summands of $FQ$.}
The radical is homogeneous. In the graded quotient $\bar A$ the
left ideal $\bar A\bar g^{n-1}$ affords a grading on $W$, since
$\bar g^{n-1}$ has rank one. Choose a homogeneous vector $w$ with
$\bar g^{n-1}w\ne0$. The projection onto the last vector of its
Jordan basis lifts to an idempotent $e\in A^0$ modulo the nilpotent
ideal $A^0\cap\operatorname{rad}A$. Put $P=(eL)[2n]$ and let
$\pi\colon L\to P[-2n]$ be the projection. The maps
\[
 r_i=\pi[2(n-i)]\circ g^{n-i}\colon L\longrightarrow P[-2i],
       \qquad 1\leq i\leq n,
\]
give an isomorphism $L\simeq\bigoplus_{i=1}^nP[-2i]$. Indeed,
modulo the radical these rows are the matrix units $E_{ni}$.
Lift the inverse column $E_{in}$ homogeneously and compose each lift
on the right with $e$. Both composites are identities modulo matrices
with entries in the nilpotent radical, and are therefore invertible.

With respect to this decomposition, the first row of $g$ is $(c_1,\ldots,c_n)$, its subdiagonal entries are $1$, and its remaining entries are zero. Here
$c_j\in\operatorname{End}^{2j}(P)$. The last row of $g^n$ is this
first row of $g$, and $gg^n=0$ makes all earlier rows of $g^n$ zero.
The last row of $g^ng=0$ gives
$c_j=(-1)^{j-1}c_1^j$ and $c_1^{n+1}=0$.
Put $D=\operatorname{End}^*(P)$. Ungraded, $A=\operatorname{Mat}_n(D)$,
so $\dim D=n+1$. The bimodule splitting makes $A$ free of rank $n^2$
over $H$ on the left. Hence left multiplication by $g^n$ has rank
$n^2$. Its image consists of the bottom rows with entries in $c_1D$,
so $\dim(c_1D)=n$. Nilpotence gives $1\notin c_1D$. Iterating
$D=\C\,1+c_1D$ now gives the basis $1,c_1,\ldots,c_1^n$ of $D$.

\smallskip\noindent\emph{Construction of the equivalence.}
Apply $F$ to the unit of $V\dashv(-)\otimes Q[2n]$ and compose with
$\pi[2n]$ to obtain a morphism of kernels $F\to V(-)\otimes P$.
Let $G$ be its cone. At $Q$ the tensor for trace duality is
$\sum_{i=0}^n h^i\otimes h^{n-i}$. In the basis $1,h,\ldots,h^n$,
the components of the morphism are therefore $\pi g^{n-i}$, with the
appropriate shifts. Those with $i\geq1$ give the identity on
$\bigoplus_{i=1}^nP[-2i]$, and the first component is
$(c_1,\ldots,c_n)$. The quotient row $(1,-c_1,\ldots,-c_n)$
identifies $GQ$ with $P$. Multiplication by $h$ sends the first basis
vector of $H$ to the second, so naturality gives $G(h)=-c_1$.
Since the powers of $c_1$ form a basis of $D$, it follows that $G$ is fully faithful on $Q$ and its shifts.

For $a\in Q^\perp$ we have $Ga=Fa[1]$, and the unit $a\to F^RFa$
is invertible. Hence $G$ is fully faithful on $Q^\perp$.
Also $\operatorname{Hom}^*(L,Fa)=0$ by adjunction. Since a shift
of $P$ is a summand of $L$, the mixed morphism spaces between $P$
and $Ga$ vanish in both directions by Serre duality. The class
$\{Q\}\cup Q^\perp$ spans $\mathcal A$, since every object in its
right orthogonal is orthogonal to itself, and Serre duality gives the
same conclusion on the left. Smoothness and properness give both adjoints to $G$, so the spanning-class criterion of \cite[Theorem~2.3]{BrSp} gives full faithfulness. The image of $G$ is then a nonzero admissible subcategory of $\mathcal B$. Its two orthogonals agree by Serre duality, and the indecomposability of $\mathcal B$ gives essential surjectivity.

Applying $G^{-1}$ to the triangle defining $G$ gives a kernel map
$U\to\mathrm{id}_{\mathcal A}$. By the enriched Yoneda lemma, such
maps form $\operatorname{End}^0(Q)=\C$. Our map is nonzero, since at
$Q$ the quotient row restricts to the identity on $1\otimes P$.
It is therefore a nonzero scalar multiple of evaluation, and taking
its fibre gives $F\simeq GJ_Q$.
\end{proof}

\begin{proof}[Construction of the equivalence in Theorem~\ref{thm:square-two}]
We apply Lemma~\ref{lem:repair-cy} with $n=2$, $\mathcal A=\Db(M)$ and $Q=\OO_M$. Since $M$ is of $\mathrm{K3}^{[2]}$ type, its structure sheaf is a $\mathbb P^2$-object, with $H^*(M,\OO_M)=\C[h]/(h^3)$ and $|h|=2$. It remains to check the hypotheses on the smooth proper category $\mathcal B$. Its Serre functor is $[4]$ because exchange preserves the product of the two Calabi--Yau forms of $\Ku(X)$ \cite[Lemma~6.5]{BO}. To see that it is indecomposable, use its admissible inclusion in $\Db([X^2/\mathfrak S_2])$. The fixed-locus formula for Hochschild homology \cite[Theorem~1.1]{Bar} gives
\[
 \HH_4([X^2/\mathfrak S_2])=
 \HH_4(X^2)^{\mathfrak S_2}\oplus\HH_4(X)=\C .
\]
Indeed, $\HH_j(X)=0$ for $j>2$ and $\HH_2(X)=\C$ by \cite[Propositions~2.3 and~2.9]{KP}. Exchange fixes the tensor square of this even-degree line. Each nonzero orthogonal factor of $\mathcal B$ has Serre functor $[4]$, so its identity contributes a nonzero class in $\HH^0\simeq\HH_4$. Additivity of Hochschild homology now gives indecomposability, since the ambient $\HH_4$ is one-dimensional.

By Lemma~\ref{lem:box-unit} the normalized square has the required adjunction kernel. The cone constructed in Lemma~\ref{lem:repair-cy} gives the untwisted equivalence $G_{\sigma,v}\colon\Db(M)\xrightarrow{\sim}\mathcal B$.
\end{proof}

\begin{proof}[Proof of Theorem~\ref{thm:uniform-moduli}]
Part \textup{(i)} follows from Proposition~\ref{prop:polarized-chamber}. Taking $v=v_i$ in the construction above gives $G_{\sigma,i}$ for every $v_i$-generic $\sigma$ in the distinguished component. For $\tau$ with charge plane $\Pi_X$, part \textup{(i)} gives a polarized isomorphism $M_{\tau,i}\simeq Z_i$. Transporting $G_{\tau,i}$ along it gives the equivalence on $Z_i$ in part \textup{(ii)}.
\end{proof}

\begin{proof}[Proof of Corollary~\ref{cor:common-stability}]
Fix one stability condition $\sigma$ in the distinguished component with charge plane $\Pi_X$. Applying Theorem~\ref{thm:uniform-moduli}\textup{(i)} to each class with this same $\sigma$ gives the two polarized isomorphisms. Part \textup{(ii)} identifies their derived categories with $\Ku(X)^{[2]}$. The resulting composition is $\Psi=G_{\sigma,1}^{-1}\circ G_{\sigma,2}$.
\end{proof}

\begin{remark}
Let $X$ be very general among ordinary GM fourfolds containing a $\rho$-plane $P=\operatorname{Gr}(2,V_3)$. Projection from $P$ gives a smooth cubic fourfold $Y$ with a distinguished cubic surface scroll and an equivalence $\Phi\colon\Ku(Y)\xrightarrow{\sim}\Ku(X)$ \cite[Proposition~5.6, Theorem~5.8 and Remark~5.9]{KP}. The scroll determines a Mukai flop from the Fano variety of lines $F(Y)$ to the dual cover $Z_1=\widetilde Y_{A^\perp}$ \cite[Propositions~3.7 and~3.8]{BFMQ}. Composing the equivalence induced by this flop \cite[Theorem~4.4]{Nam} with the cubic equivalence of \cite[Theorem~A]{KS} gives
\[
     \Db(Z_1)\simeq\Db(F(Y))\simeq\Ku(Y)^{[2]}
        \xrightarrow{\ \Phi^{[2]}\ }\Ku(X)^{[2]},
\]
where $\Phi\boxtimes\Phi$ induces $\Phi^{[2]}$ because it commutes with the exchange of the two factors.

For $X$ very general in the moduli space of ordinary GM fourfolds, the numerical Mukai lattice of $\Ku(X)$ has Gram matrix $\operatorname{diag}(2,2)$ \cite[Proposition~2.25 and Lemma~2.27]{KP}, so all its pairings are even. For every smooth cubic fourfold $Y$, the numerical Mukai lattice of $\Ku(Y)$ contains a copy of $A_2$, whose simple roots have pairing $-1$ \cite[\S2.4, (2.5)]{AT}. Since an equivalence preserves the Mukai pairing, $\Ku(X)$ cannot be equivalent to the Kuznetsov component of any smooth cubic fourfold.
\end{remark}

For a projective K3 surface $S$, the conclusion of Theorem~\ref{thm:square-two} concerning the existence of an equivalence can also be obtained from the results of \cite[\S1]{Zh}. Indeed, for a primitive Mukai vector of square two and a generic stability condition, the derived category of a nonempty moduli space is equivalent to $\Db(S^{[2]})$. The derived McKay correspondence identifies the latter category with $\Db(S)^{[2]}$ \cite[Corollary~1.3]{BKR}. Together these results give an abstract equivalence $\Db(M)\simeq\Ku(X)^{[2]}$ whenever a realization $\Ku(X)\simeq\Db(S)$ carries $\sigma$ to the distinguished component for $S$.

The proposed comparison with categorical symmetric powers in \cite[\S1]{Zh} involves a Brauer twist that vanishes in dimension four. For cubic K3 categories, such a comparison holds when the moduli space has Picard rank two and admits a rational Lagrangian fibration of divisibility one \cite[Theorem~1.8]{HaSh}.

\subsection{The construction over a curve}

To carry out the construction in a family of four-dimensional moduli spaces, we need a relative version of the projection used in Lemma~\ref{lem:repair-cy}. In this case we can describe the projection in terms of generators of two lines. In the coordinates $L=P[-2]\oplus P[-4]$ of its proof, $g=F(h)$ has lower row $(1,0)$ and $\operatorname{End}^{-2}(L)$ is spanned by the matrix unit $E_{12}$, since $\operatorname{End}^*(P)=\C[a]/(a^3)$ with $|a|=2$. Thus a generator $\alpha=tE_{12}$ satisfies $\alpha g\alpha=t\alpha$. After rescaling $\alpha$ to $E_{12}$, the projector $1-\alpha g$ is the projection onto $P[-4]$. In a family the lines for $h$ and $\alpha$ can be trivialized locally on the base.

\begin{proposition}\label{prop:relative-correction}
Let $\mathcal X\to C$ be a smooth family of ordinary complex GM fourfolds over a smooth connected complex curve and fix either distinguished class $v=v_i$ in the family. Assume there is a relative $v$-generic stability condition whose restriction to each fibre lies in the distinguished component. Suppose the relative moduli space $\pi:\mathcal M\to C$ is smooth and proper, with the stable objects forming a scalar gerbe over it. Near any prescribed finite set of fibres, after a finite base change and shrinking the base, the normalized equivariant square admits a correction
\[
    G_C:\operatorname{Perf}(\mathcal M)\xrightarrow{\sim}\
                 \Ku(\mathcal X/C)^{[2]} .
\]
Here the square and the equivalence are taken over $C$. Each fibre of $G_C$ is an equivalence constructed as in Lemma~\ref{lem:repair-cy}.
\end{proposition}

\begin{proof}
To choose the reference family, take a closed point of the generic fibre of $\mathcal M$ and normalize $C$ in its residue field. After this base change, properness extends the resulting section across the prescribed points. The scalar gerbe along the section is neutral because the Brauer group of a smooth complex curve vanishes. We may therefore lift the section to a family $E_0$ and use its determinant of cohomology to descend the normalized square to a relative kernel $F_C$. Write $L=F_C(\OO_{\mathcal M})$. The fibres of $L$ have the graded endomorphism dimensions computed in Lemma~\ref{lem:repair-cy}. Hence the cohomology sheaves of the perfect relative endomorphism complex are vector bundles and commute with base change.

Work on an affine neighbourhood of the marked points. After shrinking, trivialize $R^2\pi_*\OO_{\mathcal M}$ and the degree $-2$ endomorphism line of $L$. Their generators lift to morphisms by affineness. Denote these lifts by $h$ and $\alpha$ and put $g=F_C(h)$. The relation $\alpha g\alpha=c\alpha$ holds for a regular function $c$, which is a unit by the preceding fibrewise calculation. Rescale $\alpha$ and split the relative idempotent $1-\alpha g$. If $\pi_L$ denotes the projection to this summand, put $P_C=\operatorname{im}(\pi_L)[4]$. The evaluation map identifies $\omega_{\mathcal M/C}$ with the pullback of its direct image, a line bundle which we may trivialize locally on $C$. Relative duality now gives the same arrow as in Lemma~\ref{lem:repair-cy},
\[
        F_C(-)\longrightarrow R\pi_*(-)\otimes_C P_C ,
\]
using the scalar action of $\operatorname{Perf}(C)$ on the target. The cone is a perfect kernel with relative adjoints. Its restriction to each fibre gives the equivalence of Lemma~\ref{lem:repair-cy}, so the cones of the relative unit and counit vanish on every fibre. The derived Nakayama lemma then gives their vanishing over $C$.
\end{proof}

\section{The images of the ideals of points}\label{sec:ideals}

The functor $F$ sends the skyscraper sheaf $\OO_z$ to the normalized square $B_z$. To determine which object of $\Db(M)$ the equivalence $G_{\sigma,v}$ sends to $B_z$, we use the factorization of $F$ through the ideal of the diagonal given by Lemma~\ref{lem:repair-cy}. We then show that the images of the ideals of points, together with the image of $\OO_M$, determine $G_{\sigma,v}$ up to isomorphism by the criterion of \cite[Corollary~5.23]{HuyFM}. At the end of the section we compare the Ext groups between ideals of points with those between external powers in higher dimensions.
\par\addvspace{2\baselineskip}

\begin{proof}[Conclusion of the proofs of Theorems~\ref{thm:square-two} and~\ref{thm:ideal-factor}]
For $Q=\OO_M$, the restriction map $\OO_{M\times M}\to\OO_{\Delta_M}$ induces the evaluation $R\Gamma(M,-)\otimes\OO_M\to\mathrm{id}$. The evaluation therefore has fibre $\Phi_{I_{\Delta_M}}$, and Lemma~\ref{lem:repair-cy} gives $F\simeq G_{\sigma,v}\circ\Phi_{I_{\Delta_M}}$ at the level of kernels. Since $\OO_{\Delta_M}$ is flat over the first factor, restricting the diagonal ideal to $\{z\}\times M$ gives $I_z$. Evaluating the factorization at $\OO_z$ now gives $G_{\sigma,v}(I_z)\simeq F(\OO_z)=B_z$.
\end{proof}

Let $Y$ be a general hyperplane section of a general ordinary GM fourfold $X$. Choose a $v_1$-generic stability condition $\sigma_X$ in the family constructed for $\Ku(X)$ in \cite[Theorem~4.12]{PPZ}, and a Serre-invariant stability condition $\sigma_Y$ on $\Ku(Y)$. The minimal model of the Fano surface of conics on $Y$ is a moduli space of $\sigma_Y$-stable objects \cite[Theorem~7.12]{JLLZ}. To apply the image formula to a conic $C\subset Y$, we distinguish the two projections in \cite[Lemma~6.2]{GLZ}. The description of the fibres in the introduction uses $\operatorname{pr}_1(\OO_C(1))$, and the map to $Z_1$ in \cite[Corollary~A.9]{FGLZ} uses the projected ideal $\operatorname{pr}_X(I_{C/X})=\operatorname{pr}_2(I_{C/X})$. The rank of the projected ideal for a $\tau$-conic determines the sign of its Mukai class. The exact sequence in \cite[Proposition~6.3]{GLZ} gives $\operatorname{rk}(\operatorname{pr}_X(I_{C/X}))=9-8+1=2$, while $v_1$ has rank $-2$ by \cite[Lemma~3.1]{GLZ}. Thus $E_C=\operatorname{pr}_X(I_{C/X})[1]$ has class $v_1$. We take the common $\sigma_X$-phase of these objects as our lift for $v_1$. The points $z_C$ obtained as $C$ varies among the conics on $Y$ sweep out a Lagrangian surface in $Z_1$ by \cite[Theorem~5.3]{FGLZLag}. For each of these points, $G_{\sigma_X,1}(I_{z_C})$ is the normalized equivariant square of $E_C$.

\begin{corollary}\label{cor:ideals-detect}
Let $H:\Db(M)\to\mathcal B$ be a Fourier--Mukai equivalence, let $f$ be an automorphism of $M$, and fix $n\in\Z$. Then $H\simeq G_{\sigma,v}\circ f_*[n]$ if and only if
\[
          H(\OO_M)\simeq P[n],\qquad
          H(I_z)\simeq B_{f(z)}[n]\quad\text{for every closed }z\in M .
\]
\end{corollary}

\begin{proof}
The stated images of $\OO_M$ and $I_z$ follow from Theorem~\ref{thm:square-two} and the identification $G_{\sigma,v}(\OO_M)\simeq P$ in Lemma~\ref{lem:repair-cy}. Conversely, composing $H$ on the left with the inverse of $G_{\sigma,v}\circ f_*[n]$ gives an autoequivalence of $\Db(M)$ that fixes $\OO_M$ and each $I_z$ up to isomorphism. Since $M$ is smooth of dimension four, $\operatorname{Ext}^i(\OO_z,\OO_M)=0$ for $i=0,1$. Thus $\operatorname{Hom}(I_z,\OO_M)=\C$, generated by the inclusion. The autoequivalence preserves this inclusion up to a nonzero scalar, so it also fixes its cone $\OO_z$ up to isomorphism. By the characterization of Fourier--Mukai equivalences that preserve point sheaves \cite[Corollary~5.23]{HuyFM}, this autoequivalence is given by tensoring with a line bundle. Its value on $\OO_M$ identifies that line bundle with $\OO_M$.
\end{proof}

\begin{remark}\label{rem:higher-external-powers}
The image formula in Theorem~\ref{thm:square-two} suggests replacing the external square by the $n$-th external power. Let $v$ be a primitive class with $(v,v)=2n-2$ in a K3 category $\mathcal C$, where $n\geq2$, and let $M$ be a smooth projective hyperk\"ahler moduli space of dimension $2n$ parametrizing stable objects of class $v$ and fixed phase. Write $E_z$ for the object represented by $z\in M$. For $z\ne w$, stability and Serre duality imply that $R\operatorname{Hom}(E_z,E_w)$ is concentrated in degree one, where the Mukai pairing gives dimension $2n-2$. Endow $B_z^{(n)}=E_z^{\boxtimes n}$ with the action of $\mathfrak S_n$ by permutation of the factors. In $\mathcal C^{[n]}=(\mathcal C^{\otimes n})^{\mathfrak S_n}$ we take the invariants of $R\operatorname{Hom}(E_z,E_w)^{\otimes n}$, as in \cite[Lemma~2.2]{KrugSym}. Permuting the degree-one factors introduces the Koszul sign, so
\[
 R\operatorname{Hom}(B_z^{(n)},B_w^{(n)})
 \simeq \bigl(\textstyle\bigwedge^n\operatorname{Ext}^1(E_z,E_w)\bigr)[-n].
\]
Since $2n-2\geq n$, this complex has nonzero cohomology in degree $n$ alone. Tensoring each object by a one-dimensional vector space preserves this property.

Consider now the Hilbert cube $M=S^{[3]}$ of a K3 surface. Here $E_z$ is the ideal sheaf on $S$ of the length-three subscheme represented by $z$, whereas $I_z$ is the ideal sheaf of the point $z$ on $M$. For distinct points $z,w\in M$ we obtain
\[
 R\operatorname{Hom}(B_z^{(3)},B_w^{(3)})\simeq\C^4[-3],
 \qquad R\operatorname{Hom}_M(I_z,I_w)\simeq\C[-2]\oplus\C[-4].
\]
Indeed, $I_z=J_{\OO_M}(\OO_z)$, and the splitting of $J_{\OO_M}^R J_{\OO_M}$ in the proof of Lemma~\ref{lem:repair-cy} gives the second formula since $z\ne w$ and $R\operatorname{Hom}_M(\OO_z,\OO_M)\simeq\C[-6]$.

For a more general comparison, let $Q$ be a $\mathbb P^n$-object in $\Db(M,\beta)$ for a Brauer class $\beta$, and let $k_z,k_w$ be simple twisted point sheaves at distinct points of $M$. Put $T=R\operatorname{Hom}(k_z,Q)\otimes R\operatorname{Hom}(Q,k_w)$. The same splitting gives
\[
 R\operatorname{Hom}(J_Q k_z,J_Q k_w)\simeq\bigoplus_{j=1}^{n-1}T[2j].
\]
For $n\geq3$ this complex either vanishes or has cohomology in at least two degrees. Hence a fully faithful functor cannot send all the $J_Q k_z$ to the external powers $B_z^{(n)}$. In particular, the derived McKay equivalence for $S^{[3]}$ has a different action on point ideals. For this equivalence, \cite[Corollary~1.3]{BKR} applies to the component identified with $S^{[3]}$ in \cite[Theorem~5.1 and the remark following its proof]{Hai}.
\end{remark}

\section{Comparison with the rank-eight kernel}\label{sec:comparison}

We now compare the equivalence $\Psi=G_{\sigma,1}^{-1}\circ G_{\sigma,2}$ between the two smooth double EPW sextics with the equivalence constructed by Kapustka and Kapustka in \cite[Proposition~5.2]{KK}. If the kernel of $\Psi$ were a vector bundle in degree zero, the dimension of $\operatorname{Ext}^2(I_y,\Psi I_x)$ would be independent of $y\in Z_1$ for every fixed $x\in Z_2$. On suitable Gushel--Mukai fourfolds of discriminant twenty, we can choose the stability condition and phase lifts so that this dimension varies with $y$. By studying the inverse equivalence with $y$ fixed and $x$ varying, we obtain the same obstruction for every choice of the two phase lifts at this stability condition.
\par\addvspace{2\baselineskip}

Recall that the construction in \cite[Proposition~5.2]{KK} starts with a polarized K3 surface $(S,H)$ of degree twenty and its Fourier--Mukai partner $M_S(2,H,5)$. The rank-two universal bundle induces a rank-eight kernel on the product of their Hilbert squares. Deforming this kernel gives a vector bundle on the product of the two dual double EPW sextics. To compare it with the kernel of $\Psi$, we fix the polarized identifications of Corollary~\ref{cor:common-stability}.

For each $i$, shifting by $[2k_i]$ identifies the moduli spaces of class $v_i$ for the phase lifts $\phi_i$ and $\phi_i+2k_i$. Shifting the reference object as well leaves the determinant line unchanged. Since $2k_i$ is even, the external square acquires the shift $[4k_i]$ and retains its exchange action. Transporting the morphism that defines the correction by this shift gives $\Psi[4(k_2-k_1)]$ as the new composite.

Let $K$ be a kernel on $Z_2\times Z_1$ inducing an equivalence. Write $C=Rp_*K$, where $p$ is the projection to $Z_1$, and denote by $K_x$ the derived restriction to $\{x\}\times Z_1$. Applying $\Phi_K$ to the ideal sequence of $x$ gives a triangle
\[
 J_x\longrightarrow C\longrightarrow K_x,\qquad J_x=\Phi_K(I_x).
\]
By Corollary~\ref{cor:ideals-detect}, $\Phi_K\simeq\Psi$ precisely when
\[
  G_{\sigma,1}(C)\simeq G_{\sigma,2}(\OO_{Z_2}),\qquad
  G_{\sigma,1}(J_x)\simeq B_{2,x}\quad\text{for every }x\in Z_2 .
\]
Here $B_{i,z}$ is the normalized square of the stable object $E_{i,z}$ represented by $z\in Z_i$. We test the second condition by pairing with $B_{1,y}$.

\begin{lemma}\label{lem:mixed-ideals}
Suppose the chosen phases satisfy $\phi(E_{2,x})<\phi(E_{1,y})<\phi(E_{2,x})+1$. Write $d_x(y)=\dim\operatorname{Hom}_{\Ku(X)}(E_{2,x},E_{1,y})$. Then
\[
       \dim\operatorname{Ext}^2_{Z_1}(I_y,\Psi I_x)=\binom{d_x(y)}2 .
\]
If $K$ is a vector bundle in degree zero, $\dim\operatorname{Ext}^2_{Z_1}(I_y,\Phi_K I_x)$ is independent of $y$ for each fixed $x$.
\end{lemma}
\begin{proof}
Applying $G_{\sigma,1}$ identifies the group on the left with $\operatorname{Ext}^2(B_{1,y},B_{2,x})$. The phase inequalities and Serre duality imply that the cohomology of $R\operatorname{Hom}(E_{1,y},E_{2,x})$ is concentrated in degrees one and two. The degree-two group is dual to $\operatorname{Hom}(E_{2,x},E_{1,y})$, so it has dimension $d_x(y)$. Since the Euler pairing is $-(v_1,v_2)=0$, the degree-one group has the same dimension. In total degree two of the tensor square, exchange acts on two degree-one factors by the negative of transposition. The invariants are therefore the exterior square of the degree-one space, tensored with the determinant lines. Their dimension is $\binom{d_x(y)}2$.

For a vector bundle $K$, the derived fibre of $J_x$ at $y$ is $R\Gamma(Z_2,I_x\otimes K|_{Z_2\times\{y\}})$, which has no negative cohomology. After trivializing the canonical bundle, local duality identifies $R\operatorname{Hom}(\OO_y,J_x)$ with this fibre shifted by $[-4]$. The ideal sequence of $y$ now gives $\operatorname{Ext}^2(I_y,J_x)\simeq H^2(Z_1,J_x)$.
\end{proof}

The same calculation also determines what the restriction $C\to K_x$ would do on global sections. For the phase lifts in Lemma~\ref{lem:mixed-ideals}, $\operatorname{Ext}^j(I_y,\Psi I_x)=0$ for $j=0,1$. If $\Phi_K\simeq\Psi$ for a vector bundle $K$, the ideal sequence of $y$ gives $H^0(Z_1,J_x)=H^1(Z_1,J_x)=0$. Taking cohomology of $J_x\to C\to K_x$ shows that every section of $K_x$ must extend uniquely to a section of $K$ on the product.

\begin{samepage}
\begin{theorem}\label{thm:distinct-kernel}
For some smooth ordinary GM fourfolds of discriminant twenty with both double EPW sextics smooth, there is a choice of the common stability condition in Corollary~\ref{cor:common-stability} for which $\Psi$ has no vector bundle kernel in degree zero. Here the phase lifts for $v_1$ and $v_2$ are $1$ and $1/2$, respectively. In particular, $\Psi$ differs from the equivalence defined by the rank-eight bundle of \cite[Proposition~5.2]{KK}.
\end{theorem}
\end{samepage}

\begin{proof}
By Lemma~\ref{lem:mixed-ideals}, it suffices to find a point $x$ for which $d_x(y)$ vanishes at one point of $Z_1$ and is at least two at another, since $\binom{d_x(y)}2$ then takes two different values. To do this, we realize $x$ by the dual of a bundle $W$ on a K3 surface $S$, and $y$ by the ideal $I_\xi$ of a length-two subscheme of $S$. In this description $d_x(y)=h^0(S,W\otimes I_\xi)$, so the question becomes whether the evaluation of sections of $W$ on $\xi$ can have both full rank and corank at least two.

\smallskip\noindent\emph{The K3 model.} Choose a very general period of discriminant twenty in the family constructed in \cite[Theorem~3.3]{HS}. It avoids both discriminant-ten divisors, so both double covers are smooth \cite[Remark~5.29]{DKper}. As in the proof of \cite[Theorem~4.18(1)]{PPZ}, we may choose an ordinary period partner $X$ with smooth canonical quadric. This choice of period partner preserves both double covers.

Write $v=v_1$ and $u=v_2$. The algebraic Mukai lattice has rank three and determinant $-20$ and contains $\langle v,u\rangle$ primitively \cite[Corollary~3.5]{Per}. Complete $v,u$ to a basis by a vector $k$. Adding multiples of $v,u$ allows us to take $(k,v),(k,u)$ in $\{0,1\}$. Since $k^2$ is even, the determinant equation
\[
             4k^2-2(k,v)^2-2(k,u)^2=-20
\]
gives $(k,v)=(k,u)=1$ and $k^2=-4$. The vector $e=-k-u$ is isotropic, with $(e,v)=-1$ and $(e,u)=-3$. For an $e$-generic stability condition the moduli space of class $e$ is a K3 surface $S$ \cite[Theorem~1.5 and Lemma~5.9]{PPZ}. The pairing with $v$ gives a determinant line of scalar weight one on the gerbe, so the universal family is untwisted. It induces an equivalence $\Db(S)\simeq\Ku(X)$ preserving the distinguished components and taking the point class to $e$.

The inverse images of $v,u$ have ranks one and three. The algebraic Mukai lattice of $S$ is the orthogonal sum of a hyperbolic plane and $\operatorname{Pic}(S)$, so $\operatorname{Pic}(S)=\Z H$ with $H$ ample and $H^2=20$. After tensoring by a line bundle, we may take $v=(1,0,-1)$. Orthogonality and $u^2=2$ give $u=(3,\pm H,3)$.

To determine the sign, we use the relative conic of class $2\xi$ in $p\colon P=\mathbb P_Y(\mathcal E)\to Y$ from \cite[Lemma~2.1]{PPZ}. Here $\xi=c_1(\OO_P(1))$ and $\mathcal E=\mathcal S_Y\oplus\OO_Y(-h)$, where $h$ and $\mathcal S_Y$ are the hyperplane class and the spinor bundle on the quadric threefold $Y$. The tautological bundle satisfies $[\mathcal U]=[\OO_P]+[p^*\mathcal S_Y]-[\OO_P(\xi-h)]$ in $K(P)$.

For $v,u$ as in \cite[Lemma~3.1]{GLZ}, the successive mutations through $\mathcal U_X$ and $\OO(-h)$ in \cite[(2-26)]{PPZ} have Euler coefficients $(-2,-2)$ on $v$ and $(0,0)$ on $u$ by Riemann--Roch and \cite[(4-5)]{PPZ}. We retain $\operatorname{ch}_4(v)=-[\mathrm{pt}]/2$ when computing these coefficients and truncate the Chern characters only after both mutations. Through codimension three this gives
\[
 f_v=-2+c_2(\mathcal U)+2\operatorname{ch}(\mathcal U)+2e^{-h},
 \qquad f_u=-4+2\xi-\xi^3/6.
\]
For $w=v,u$, we use $\operatorname{ch}(\mathcal G^\vee)=e^h+e^{\xi-h}$ in the final pushforward \cite[(2-23)--(2-24)]{PPZ}. By the Grothendieck--Riemann--Roch Theorem, the ordinary Chern character through codimension two is the corresponding part of
\[
 p_*\!\left((1-e^{-2\xi})(e^h+e^{\xi-h})
        \operatorname{td}(p^*\mathcal E\otimes\OO_P(\xi))\,f_w\right).
\]
Using $p_*\xi^2=1$, $p_*\xi^3=2h$ and $p_*\xi^4=5h^2/2$ gives the triples $(8,-12,9)$ and $(-8,8,-4)$ in the basis $1,h,h^2$. Multiplication by $(1-h^2/8)e^{5h/4}$ gives the twisted Clifford characters $(8,-2,-3/4)$ and $(-8,-2,3/4)$. Since $h^3=2$, the charge of a triple $(r,c,d)$ is $2c+\mathrm i(2d-\alpha^2r)$ by \cite[Lemmas~4.4 and~4.10]{PPZ}. Hence for $0<\alpha<1/4$ we obtain
\[
 Z_\alpha(v)=-4-\mathrm i(3/2+8\alpha^2),\qquad
 Z_\alpha(u)=-4+\mathrm i(3/2+8\alpha^2).
\]
The determinant of these two charges in the basis $(1,\mathrm i)$ is $-12-64\alpha^2<0$.\footnote{The values of the two charges printed in \cite[proof of Lemma~4.17, p.~3099]{PPZ} differ from those above. In the same order $(v,u)$ they give the determinant $-306-32\alpha^2$, which is also negative.} Its sign is constant on the distinguished component, since the kernel of a charge is negative definite and $\langle v,u\rangle$ is positive definite. On $S$ the geometric charge $(e^{\mathrm i tH},-)$ for $t\gg0$ takes $v$ to $1+10t^2$ and has imaginary part $\pm20t$ on $u$. Consequently $u=(3,-H,3)$.

\smallskip\noindent\emph{Stable representatives in a common chamber.} To construct a representative of $u=(3,-H,3)$, take a general smooth curve $C_0\in|H|$. The Brill--Noether Theorem gives a $g^2_{10}$ on $C_0$. The Brill--Noether--Petri Theorem for curves on a K3 surface \cite{Laz} excludes both a $g^2_9$ and a $g^3_{10}$. Thus the $g^2_{10}$ is complete, and its line bundle $A_0$ and the residual line bundle $K_{C_0}\otimes A_0^{-1}$ are both base-point-free with three sections each. Let $W$ be the Lazarsfeld--Mukai bundle dual to the kernel of $H^0(A_0)\otimes\OO_S\to A_0$, where $A_0$ is viewed as a sheaf on $S$. By \cite[Proposition~2.1]{LC}, $W$ is globally generated with $h^0(S,W)=6$, $c_1(W)=H$ and $c_2(W)=10$. Its Mukai vector is therefore $(3,H,3)$.

To see that $W$ is slope-stable, suppose it admits a proper torsion-free quotient of slope at most that of $W$. The quotient is globally generated, and its determinant must be trivial since $H$ generates the Picard group. Generically independent sections would then identify its double dual with a trivial bundle, giving a nonzero morphism from $W$ to $\OO_S$. The defining sequence of $W$ gives $H^0(W^\vee)=0$, a contradiction.

We next choose a stability condition at which both $W^\vee$ and the ideals $I_\xi$ are stable. We take the geometric stability condition with $B=-3H/10$ and $\omega=H/10$ considered in \cite[\S3]{LiuHilb} in the study of the involution on the Hilbert square of a K3 surface of Picard rank one. In the notation of that paper $n=2$, $t=10$, and $(a,b)=(3,1)$ is the minimal positive solution of $a^2-10b^2=-1$. The involution of $S^{[2]}$ is biregular by \cite[Theorem~1.1]{BCNS}, since $x^2-40y^2=5$ has no solution modulo eight. The wall calculation therefore puts this charge in the Gieseker chamber for $(1,0,-1)$ \cite[Propositions~3.8 and~3.14]{LiuHilb}. In particular all the ideals $I_\xi$ remain stable at this charge.

To check stability of $W^\vee[1]$ at the same charge, observe that the imaginary part on $(r,cH,s)$ is $(10c+3r)/5$. The object $W^\vee[1]$ lies in the tilted heart with $10c+3r=1$, so its imaginary part is the smallest positive value that can occur. Objects of imaginary part zero in this heart are extensions of zero-dimensional sheaves and shifted slope-semistable sheaves of slope $B$. Neither type of object admits a nonzero morphism to $W^\vee[1]$, by local freeness and the strict inequality $-1/3<-3/10$ for the slopes in units of $H$. Any proper nonzero subobject therefore has the same imaginary part as $W^\vee[1]$, and its quotient has phase one. The subobject has smaller phase, proving stability.

The charge vector is
\[
           e^{B+\mathrm i H/10}=\tfrac{1+3\mathrm i}{10}v
                               +\tfrac{3-\mathrm i}{10}u .
\]
Its plane is $\langle v,u\rangle_{\mathbb R}$. The charges of $I_\xi$ and $W^\vee$ are $(1+3\mathrm i)/5$ and $(3-\mathrm i)/5$, respectively. Since $I_\xi$ and $W^\vee[1]$ belong to the tilted heart, a common rotation gives the unshifted sheaves $I_\xi$ and $W^\vee$ phases $1$ and $1/2$, respectively. With these lifts the phase inequalities of Lemma~\ref{lem:mixed-ideals} hold. Under the polarized identifications of Proposition~\ref{prop:polarized-chamber}, $W^\vee$ gives a point $x\in Z_2$ and $I_\xi$ gives a point $y_\xi\in Z_1$.

\smallskip\noindent\emph{The jump in the mixed Ext group.} It remains to vary $\xi$ while keeping the bundle $W$ fixed. The number $d_x(y_\xi)=h^0(S,W\otimes I_\xi)$ is the corank of the evaluation map between rank-six bundles
\[
 H^0(S,W)\otimes\OO_{S^{[2]}}\longrightarrow W^{[2]},
\]
where $W^{[2]}$ has fibre $H^0(\xi,W|_\xi)$. Fix a point $p\in S$ and choose a basis for the three-dimensional space of sections of $W$ vanishing at $p$. These sections are independent at a general point of $S$. Otherwise their saturated span would have rank at most two and trivial determinant by slope stability and generic generation. Its double dual would then be a trivial bundle of rank at most two, which cannot admit three linearly independent global sections. Evaluation is therefore an isomorphism for $\xi=\{p,q\}$ with $q$ general.

To find a subscheme where the evaluation has corank at least two, we use the localized degeneracy class, which is supported on the required locus even when it has excess dimension. By the Thom--Porteous formula \cite[\S14.4]{Ful}, its degree is
\[
   \int_{S^{[2]}}\!\big(c_2(W^{[2]})^2-c_1(W^{[2]})c_3(W^{[2]})\big)=2.
\]
To compute this degree, let $b\colon\operatorname{Bl}_{\Delta}(S^2)\to S^2$ be the blow-up along the diagonal, with exceptional divisor $D$, and let $q$ be the degree-two map from the blow-up to $S^{[2]}$. Write $W_j=b^*p_j^*W$. Evaluation at the first point gives $0\to W_2(-D)\to q^*W^{[2]}\to W_1\to0$. In cohomology, write $h_j$ and $a_j$ for the pullbacks of $H$ and $10[\mathrm{pt}]$ from the $j$th factor. The total Chern class of $q^*W^{[2]}$ is then
\[
 (1+h_1+a_1)\big((1-D)^3+h_2(1-D)^2+a_2(1-D)\big).
\]
Using $b_*D^2=-[\Delta]$, $b_*D=b_*D^3=0$ and $\int D^4=\int_S c_2(S)=24$, we find contributions of $200,-340,144$ from the terms in $D^0,D^2,D^4$, respectively, on the blow-up. Dividing by the degree of $q$ gives $(200-340+144)/2=2$. The locus of corank at least two is therefore nonempty.

We have exhibited one subscheme $\xi$ for which $d_x(y_\xi)=0$ and shown that there is another for which $d_x(y_\xi)\geq2$. By Lemma~\ref{lem:mixed-ideals}, the dimension of $\operatorname{Ext}^2(I_{y_\xi},\Psi I_x)$ therefore varies with $\xi$, which excludes a vector bundle kernel in degree zero.
\end{proof}

\begin{corollary}\label{cor:all-phase-lifts}
Fix $X$ and the common stability condition $\sigma$ constructed in the proof
of Theorem~\ref{thm:distinct-kernel}. Let
$\Psi\colon\Db(Z_2)\xrightarrow{\sim}\Db(Z_1)$ be the equivalence for the
phase lifts $1$ and $1/2$. For every $m\in\Z$, the equivalence $\Psi[4m]$
has no Fourier--Mukai kernel which is a vector bundle in degree zero.
In particular this holds for every choice of the two phase lifts, with the
reference objects and the correction transported by the corresponding shifts.
\end{corollary}

\begin{proof}
For a vector bundle kernel $K$ in degree zero, put $J_x=\Phi_K(I_x)$.
The derived fibre of $J_x$ at $y$ has cohomology in nonnegative degrees.
Local duality on the fourfold and the ideal sequence of $y$ therefore give
\[
   \operatorname{Ext}^j(I_y,J_x)\simeq H^j(Z_1,J_x)
   \qquad (j\leq 2),
\]
as in Lemma~\ref{lem:mixed-ideals}. For fixed $x$ these dimensions are
independent of $y$. The same observation applies with the two covers exchanged.

Write $d_x(y)=\dim\operatorname{Hom}(E_{2,x},E_{1,y})$ for the original
phase lifts. The proof of Theorem~\ref{thm:distinct-kernel} gives $x_0$
and $y_0,y_1$ with $d_{x_0}(y_0)=0$ and $d_{x_0}(y_1)\geq 2$. If
$\Psi[4m]=\Phi_K$ for $m\geq0$, then
$\operatorname{Ext}^2(I_y,\Psi I_{x_0})=
\operatorname{Ext}^{2-4m}(I_y,\Phi_K I_{x_0})$ has constant dimension
in $y$, contrary to Lemma~\ref{lem:mixed-ideals}.

For the inverse equivalence we need to vary $x$ with $y=y_0$ fixed.
In the K3 model used in the proof of Theorem~\ref{thm:distinct-kernel},
take a quasi-universal family $\mathcal U_2$ of similitude $\rho$ on
$S\times Z_2$, with projections $p_S$ and $p$ to $S$ and $Z_2$.
Consider the perfect complex
\[
   C=Rp_*R\mathcal Hom(p_S^*E_{1,y_0},\mathcal U_2).
\]
The phase inequalities, Serre duality on $S$, and $(v_1,v_2)=0$ show that
the fibre at $x$ has cohomology only in degrees one and two, both of dimension
$\rho\,d_x(y_0)$. By the determinant construction of the Mukai morphism,
$c_1(\det C)=\pm\rho\,\theta_{v_2}(v_1)\ne0$
\cite[Remark~2.17 and Theorem~3.6]{BM}. Thus $C$ has a nonzero fibre,
and $d_x(y_0)>0$ for some $x$.

In the opposite order, $R\operatorname{Hom}(E_{2,x},E_{1,y_0})$ has
cohomology in degrees zero and one. In degree zero the exchange invariants
of its tensor square form the ordinary symmetric square. Hence
\[
  \dim\operatorname{Hom}(I_x,\Psi^{-1}I_{y_0})
  =\dim\operatorname{Hom}(B_{2,x},B_{1,y_0})
  =\binom{d_x(y_0)+1}{2}.
\]
This dimension vanishes at $x_0$ and is positive for some $x$.
If $\Psi[4m]=\Phi_K$, the adjoint kernel formula gives
$\Psi^{-1}=\Phi_{(K^\vee)^{\mathrm{tr}}}[4+4m]$, where the superscript
interchanges the factors. For $m\leq-1$ the displayed Hom group is therefore an Ext group in degree
$4+4m\leq0$ for a vector bundle kernel on $Z_1\times Z_2$. Applying the
first observation of the proof with the two covers exchanged would make
its dimension independent of $x$, a contradiction.
\end{proof}

\section{Higher Hilbert powers}\label{sec:higher-powers}

To study the analogue of Theorem~\ref{thm:uniform-moduli} for higher Hilbert powers, we consider a primitive class $v=av_1+bv_2$ in the canonical sublattice $N_0=\Z v_1\oplus\Z v_2$. Put $m=a^2+b^2$ and $n=m+1$. For a $v$-generic stability condition in the distinguished component and a fixed lift of the phase, the moduli space $M_v$ has dimension $2n$. We ask whether $\Db(M_v)$ is equivalent to the categorical Hilbert power $\Ku(X)^{[n]}=(\Ku(X)^{\otimes n})^{\mathfrak S_n}$, where throughout this section equivalences are understood to be $\C$-linear and exact.

Suppose first that $X$ lies on a divisor where $\Ku(X)\simeq\Db(S)$ for a K3 surface $S$. By the derived McKay correspondence, $\Ku(X)^{[n]}$ is then equivalent to $\Db(S^{[n]})$ \cite[Corollary~1.3]{BKR}, \cite[Theorem~5.1]{Hai}. We can therefore compare two moduli spaces on the same K3 surface. Their Mukai vectors have the same square, but their divisibilities in the algebraic Mukai lattice can differ. When $n$ is odd, this difference can be detected in the integral Hodge lattice introduced in \cite{Bec}.

\subsection{Divisibility on a K3 fibre}
Let $L$ be the Mukai lattice of $\Ku(X)$, let $N=L^{1,1}\cap L$ be its algebraic part, and write $K=v^\perp$. The divisibility $d=\operatorname{div}_N(v)$ is the positive generator of the ideal $(v,N)\subset\Z$. The Mukai isometry $\theta_v$ identifies $K$ with $H^2(M_v,\Z)$ \cite[Theorem~1.5(3)]{PPZ}. Under this identification the inclusion $K\subset L$ represents Markman's distinguished embedding. Indeed, this is the embedding on a K3 fibre, and the relative Mukai morphism used in the proof of \cite[Theorem~1.5]{PPZ} identifies the embeddings by parallel transport \cite[proof of Theorem~29.2]{BLMNPS}, \cite[Corollary~9.5 and Theorem~9.8]{Mk}. Choose a $\delta$-class $\delta=v+2mu$ with $u\in L$ isotropic and $(u,v)=-1$. Let $\beta_v\in\operatorname{Br}(M_v)$ be the class of $\theta_v(\delta)/(2m)$ \cite[Lemma~2.2 and Definition~2.3]{Zh}.

\begin{lemma}\label{higher-lem:discs}
The class $\beta_v$ has order $d$. Suppose $d\mid m$ and put $D=|\operatorname{disc}N|$. The absolute discriminant of the algebraic part of the integral Beckmann lattice of $M_v$ is $2mD/d^2$. On a fibre admitting an untwisted K3 realization $\Ku(X)\simeq\Db(S)$ preserving the distinguished component, the corresponding discriminant for $S^{[n]}$ is $2mD$.
\end{lemma}
\begin{proof}
Under $\theta_v$, two rational lifts of the same Brauer class differ by an element of $K+(N\cap K)_{\mathbb Q}$. Thus $j\beta_v=0$ precisely when $x-j\delta/(2m)$ is rational algebraic for some $x\in K$. Since $\delta=v+2mu$, this implies that $x-ju$ lies in $N$ and satisfies $(x-ju,v)=j$. Conversely, any $p\in N$ with $(p,v)=j$ gives $x=p+ju\in K$ with this property. The possible values of $j$ form $d\Z$.

Writing $\delta$ also for its image in $H^2(M_v,\Z)$, the integral lattice in \cite[Definitions~5.2 and~5.6]{Bec} is $e^{-\delta/2}(U\oplus K)$, where $U$ is algebraic in the rational extended Hodge structure. Since $d\mid m$, we can choose $t_0\in N$ with $(t_0,v)=m$. The class $x=t_0+mu$ belongs to $K$, and $\delta/2-x=v/2-t_0$ is rational algebraic. Since $K$ is even, $e^{-x}$ preserves $U\oplus K$ integrally. The rational Hodge isometry $e^{-(\delta/2-x)}$ thus takes $U\oplus K$ onto the integral Beckmann lattice, whose algebraic part is isometric to $U\oplus(N\cap K)$. Pairing with $v$ gives
\[
 [N:\Z v\oplus(N\cap K)]=2m/d,
 \qquad |\operatorname{disc}(N\cap K)|=2mD/d^2.
\]
The Hilbert vector $(1,0,1-n)$ pairs to $-1$ with the class of a point, so the same calculation with $d=1$ gives the last assertion.
\end{proof}

On an untwisted K3 fibre, \cite[Theorem~1.5]{Zh} gives an equivalence $\Db(M_v,n\beta_v)\simeq\Db(S^{[n]})$. By Lemma~\ref{higher-lem:discs}, the twist vanishes whenever $d\mid n$. To see why the same condition is necessary for an untwisted equivalence, observe that $(v,v_1)=2a$ and $(v,v_2)=2b$. Since $a$ and $b$ are coprime, $d\mid\gcd(2a,2b)=2$. If $d$ does not divide $n$, then $d=2$ and $n$ is odd, so $d\mid m$. In this case the two discriminants in Lemma~\ref{higher-lem:discs} differ by a factor of four, whereas a derived equivalence would induce an integral Hodge isometry of the Beckmann lattices \cite[Theorem~9.2]{Bec}. A related discriminant obstruction for moduli spaces on a K3 surface appears in \cite[Theorem~5.17]{MM}.

\subsection{Variation along the special divisors}
We now determine the divisibility of $v$ along two series of divisors in the moduli space of ordinary GM fourfolds. Work on the locus where the canonical quadric is smooth, and let $X$ be very general on a divisor of discriminant $D$, where $D\equiv2,4\pmod8$ and each odd prime factor of $D$ is congruent to $1\pmod4$. Then $N$ has rank three and absolute discriminant $D$, and $X$ has an untwisted associated K3 surface of degree $D$ \cite[\S\S2.2, 4.2]{BP}, \cite[Theorem~1.9 and proof of Corollary~1.11]{PPZ}. One can take the realization to preserve the distinguished component. Indeed, apply \cite[Theorem~1.5 and Lemma~5.9]{PPZ} to an isotropic generator of a hyperbolic plane in $N$. The other generator gives a determinant line of weight one up to sign on the stable-object gerbe of the moduli K3 surface, so this gerbe is neutral.

The plane $N_0$ is primitive since its discriminant group has no nonzero isotropic element. Extend $v_1,v_2$ to a basis of $N$ by a vector $t$ and write $p=(v_1,t)$, $q=(v_2,t)$, $t^2=2s$. The Gram matrix gives
\[
    -D=8s-2(p^2+q^2),\qquad d=\gcd(2,ap+bq).
\]
Reducing the first equality modulo eight shows that $p$ and $q$ are both odd when $D\equiv4\pmod8$, and have opposite parity when $D\equiv2\pmod8$. Suppose now that $a$ and $b$ are both odd, so that $n$ is odd. Then $ap+bq$ is even on the first series of divisors and odd on the second. Hence $v$ has divisibility two on the first series and divisibility one on the second. This calculation applies to either component when the divisor is reducible.

For example, when $D=20$ we can choose $t$ so that $p=q=1$ and $t^2=-4$. For $v=v_1+v_2$ the classes $v_1-v_2,t-v_2$ form a basis of $N\cap v^\perp$ with Gram matrix $\left(\begin{smallmatrix}4&2\\2&-4\end{smallmatrix}\right)$, whereas the Picard lattice of $S^{[3]}$ has Gram matrix $\operatorname{diag}(20,-4)$. Applying Lemma~\ref{higher-lem:discs} to $v_1+bv_2$ for $b=1,2,3$ gives the following absolute discriminants for the algebraic parts of the integral Beckmann lattices.
\begin{center}
\small
\begin{tabular}{ccccc}
\hline
$(a,b)$ & Hilbert order $n$ & $d$ & $M_v$ & $S^{[n]}$ \\
\hline
$(1,1)$ & $3$ & $2$ & $20$ & $80$ \\
$(1,2)$ & $6$ & $1$ & $200$ & $200$ \\
$(1,3)$ & $11$ & $2$ & $100$ & $400$ \\
\hline
\end{tabular}
\end{center}
In the middle row $d=1$, so \cite[Theorem~1.5]{Zh} gives an untwisted equivalence with $\Db(S^{[6]})$. The first and third rows instead give fibres on which the discriminants exclude an equivalence. To use such fibres to prove Theorem~\ref{thm:higher-odd}, we compare the existence of equivalences on a very general fibre and on the fibres over an open subset of the base.

\begin{lemma}\label{higher-lem:spread}
Let $Y\to B$ and $W\to B$ be smooth projective families over an irreducible complex variety. Let a finite group $G$ act on $W$ over $B$. Suppose a relative perfect kernel on the square of $[W/G]$ over $B$ projects fibrewise onto admissible subcategories $\mathcal A_b$. If the complex points with $\Db(Y_b)\not\simeq\mathcal A_b$ are Zariski dense, then this inequivalence holds for very general $b$.
\end{lemma}
\begin{proof}
We show that if an equivalence exists at a very general point, then an equivalence exists on every fibre over a nonempty open subset of $B$. Choose a countable algebraically closed field of definition $k$ for the families, the action and the projector $\Pi$. A very general complex point lies over the generic point of $B_k$. Suppose that there is an equivalence at such a point. Composing with the inclusion gives a fully faithful functor to $\operatorname{Perf}([W_b/G])$, hence a Fourier--Mukai kernel $P$ by \cite[Theorem~1.1]{Peng}. Write $P^R$ for the right adjoint kernel and put $R=P^R*\Pi_b$. The projector restricts to the identity on its image, so $\Pi_b*P$ and $P$ represent isomorphic fully faithful functors. The uniqueness assertion in \cite[Theorem~1.1]{Peng} identifies their kernels. The unit $\OO_{\Delta_{Y_b}}\to P^R*P$ is an isomorphism by full faithfulness. The counit $(P*P^R)*\Pi_b\to\Pi_b$ is an isomorphism on every object, since the image of $\Pi_b$ is the image of $P$. The cones of these two kernel maps induce zero functors and hence vanish by \cite[Theorem~1.2(2)]{BFN}. We obtain
\[
 R*P\simeq\OO_{\Delta_{Y_b}},\qquad P*R\simeq\Pi_b,\qquad \Pi_b*P\simeq P.
\]
Write $\C$ as the filtered union of its finitely generated $k(B_k)$-subalgebras. The underlying products of schemes are quasi-compact and separated, and the transition maps are affine. By \cite[Proposition~3.20.1]{TT}, the finitely many perfect complexes and morphisms in question descend to a common stage. After enlarging it, the maps and their inverses satisfy the same identities. For the finite quotients this follows by writing each equivariant perfect complex as a summand of the induction of its underlying complex. The equivariant idempotents and morphisms descend as well, since averaging projects onto invariants. Convolution commutes with base change by properness and smoothness. Specializing to a closed point of the resulting scheme of finite type over $k(B_k)$ gives the identities over a finite extension of $k(B_k)$. After shrinking $B_k$, the kernels and the three identities extend over a finite surjective cover of a nonempty open subset. Every complex point of this open subset lifts to the cover, so the three identities yield an equivalence on each of its fibres. This contradicts the assumed density of points where $\Db(Y_b)\not\simeq\mathcal A_b$.
\end{proof}

\begin{proof}[Proof of Theorem~\ref{thm:higher-odd}]
Fix coprime odd integers $a,b$. We use the divisors of discriminant $D=4\cdot5^j$ to exclude an equivalence at a very general point. The divisors of discriminant $D=2\cdot5^j$ will also give examples where an equivalence does exist. For $j\ge1$, both sequences satisfy the criterion above for the existence of an associated K3 surface. Each gives infinitely many distinct divisors in the ordinary GM parameter space. The canonical quadric is smooth for a general choice of the Pl\"ucker point over the corresponding general Lagrangian, as in \cite[proof of Theorem~4.18(1)]{PPZ}, and the period map is smooth and dominant \cite[Lemma~5.12]{PPZ}. A proper closed subset contains only finitely many distinct prime divisors. It follows that the very general points of the divisors in each series form a Zariski dense subset of the parameter space. On the first series $d=2$ and $n$ is odd, so the discriminant calculation excludes an equivalence. On the second series $d=1$, giving a Zariski dense set of points where $\Db(M_v)\simeq\Ku(X)^{[n]}$.

Choose a parameter chart carrying the universal fourfold $\mathcal X\to B$. After restriction to a nonempty open there is a smooth projective family $\mathcal M_v\to B$ by \cite[Theorem~5.15(2) and proof of Theorem~1.7]{PPZ}. Apply Lemma~\ref{higher-lem:spread} with $Y=\mathcal M_v$, $W=\mathcal X_B^n$ and $G=\mathfrak S_n$. The relative exceptional collection gives a mutation kernel $p$ for the projection to the Kuznetsov component. On the quotient the projector is $\operatorname{Ind}_{\Delta G}^{G\times G}(p^{\boxtimes n})$, with the diagonal permutation action. Its formation commutes with base change. The first series supplies the dense set of inequivalent fibres required by the lemma. It remains to see that the conclusion holds for every $v$-generic stability condition. At a very general point $N=N_0$, and the central charge of every stability condition in the distinguished component induces a real isomorphism $N_{\mathbb R}\to\C$ by \cite[Theorem~1.4]{PPZ}. The classes of stable factors of the same phase would therefore lie on the same ray in $N_{\mathbb R}$. A primitive vector cannot be a sum of two or more nonzero lattice vectors on its ray, so $v$ has no walls. The resulting moduli space is independent of the stability condition up to a shift of the phase. Taking the union of the exceptional loci over the countably many pairs gives the simultaneous assertion. For $v=v_1+v_2$ the moduli space at a very general point is the double EPW cube \cite[Corollary~1.3]{KKM}.
\end{proof}

\subsection{The conic over the double EPW cube}\label{higher-subsec:conic}

We return to the double EPW cube. The general geometric fibre of the twisted-cubic map is a projective line, so the smooth projective model of its generic fibre is a conic over $\C(\widetilde C_X)$. To determine its Brauer class, we first identify the obstruction to descending the universal object from the moduli stack.

\begin{proposition}\label{higher-prop:conic}
Let $v$ be a primitive vector in $\Z v_1\oplus\Z v_2$ and let $M_v=M_\sigma(\Ku(X),v)$ for a $v$-generic stability condition in the distinguished component. The Brauer class $\alpha_v$ of the scalar gerbe of stable objects over $M_v$ equals $\beta_v$.

For a very general ordinary GM fourfold $X$ and $v=v_1+v_2$, put $k=\C(\widetilde C_X)$. The generic fibre of the twisted-cubic map to $\widetilde C_X$ is birational over $k$ to a conic of Brauer class $\alpha_v|_k$ and index two. In particular, the map has no rational section.
\end{proposition}

\begin{proof}
Write $L=\widetilde H(\Ku(X),\Z)$, $N=L^{1,1}\cap L$, $2m=v^2$, and $d=\operatorname{div}_N(v)$. Since $v$ is primitive in the canonical plane, $d$ divides two. Every class $x\in N$ is represented by an algebraic $K$-theory class. Indeed, for $j\gg0$ the primitive part of $x+jv$ has positive square and is represented by a stable object by \cite[Theorem~1.5(1)]{PPZ}. Taking the corresponding multiple and subtracting $jv$ gives $x$. The determinant of the pairing of $x$ with the universal object on the gerbe has weight $\chi(x,v)=-(x,v)$. A line of weight $w$ trivializes the $w$-th power of the gerbe class. Hence $d\alpha_v=0$.

We compare the two classes after splitting $\alpha_v$. By Gabber's Theorem, $\alpha_v$ has an Azumaya representative on the smooth projective variety $M_v$ \cite[Theorem~3.3.2]{CTS}. Its Severi--Brauer scheme $p\colon Z\to M_v$ carries a universal family $\mathcal E$ on $X\times Z$, since $p^*\alpha_v=0$. With $q_X,q_Z$ the two projections, let
\[
   F(x)=c_1\!\left(q_{Z!}\bigl(q_X^*(x^\vee)[\mathcal E]\bigr)\right)
          \in H^2(Z,\Z),\qquad x\in L\subset K^0_{\mathrm{top}}(X).
\]
The topological $K$-theory pushforward makes $F$ integral, and the determinant of cohomology makes $F(v)$ algebraic. On $v^\perp$, $F$ agrees up to sign with $p^*\theta_v$ over $\mathbb Q$ \cite[Theorem~1.5(3)]{PPZ}, \cite[proof of Theorem~29.2]{BLMNPS}. In fact, a quasi-universal family of similitude $r$ pulls back to $\mathcal E$ tensored with a rank-$r$ bundle from $Z$. For $x\perp v$ its degree-two transform is $rF(x)$ because its degree-zero term before tensoring is $\chi(x,v)=0$.

Write $\delta=v+2mu$ as in Lemma~\ref{higher-lem:discs}. The rational lift of $p^*\beta_v$ is, up to sign, $F(u)+F(v)/(2m)$. The first summand is integral and the second is rational algebraic, so $p^*\beta_v=0$. Over $k_v=\C(M_v)$, Amitsur's Theorem identifies the kernel of restriction to $k_v(Z_{k_v})$ with $\langle\alpha_v|_{k_v}\rangle$ \cite[\S6.1, (6.1)]{CTS}. Since $\operatorname{Br}(M_v)\to\operatorname{Br}(k_v)$ is injective \cite[Theorem~3.5.4]{CTS}, we have $\beta_v\in\langle\alpha_v\rangle$. Lemma~\ref{higher-lem:discs} gives $\operatorname{ord}(\beta_v)=d$. Since $d\alpha_v=0$ and $d\mid2$, the cyclic group generated by $\alpha_v$ has order $d$ and has a unique element of order $d$. It follows that $\beta_v=\alpha_v$.

For very general $X$ and $v=v_1+v_2$ we have $N=N_0$ and $d=2$. In the convention of \cite[(2.4)]{FGLZ}, $v_1=\Lambda_1$ and $v_2=-\Lambda_2$. Thus \cite[\S5.2]{FGLZ} identifies $M_v$ birationally with the double EPW cube. Both varieties have Picard rank one, so the birational map is an isomorphism, in agreement with \cite[Corollary~1.3]{KKM}. The map from $\operatorname{Hilb}^{3t+1}(X)$ sends a general curve $C$ to $\operatorname{pr}_X(I_C(H))$ and has general geometric fibre $\mathbb P^1$ \cite[Theorem~5.5 and \S5.2]{FGLZ}. Let $P/k$ be the smooth projective model of its generic fibre. Over $k(P)$, projecting the universal ideal yields a stable object representing the generic point of the moduli space, so $\alpha_v|_{k(P)}=0$. Applying Amitsur's Theorem to the conic $P$ gives $\alpha_v|_k\in\langle[P]\rangle$. The left-hand side has order two, hence $[P]=\alpha_v|_k$. A nonsplit conic has index two.
\end{proof}

\subsection{An even Hilbert power at discriminant twenty-six}

When $n$ is even, $n\beta_v$ vanishes on every untwisted K3 fibre, including those for which the moduli space has no universal object. We illustrate this in Hilbert order six by considering two Mukai vectors on the same GM fourfold. For the associated K3 surface $S$, the derived categories of both moduli spaces are equivalent to $\Db(S^{[6]})$. Precisely one of the two moduli spaces is birational to the Hilbert scheme of six points on a K3 surface.

\begin{proposition}\label{higher-prop:even}
Let $X$ be a very general ordinary GM fourfold on a component of the divisor of discriminant $26$, with associated K3 surface $S$. After interchanging $v_1$ and $v_2$ if necessary, put $v=v_1+2v_2$ and $w=2v_1+v_2$. For generic stability conditions in the distinguished component, the moduli spaces $M_v$ and $M_w$ satisfy
\[
      \Db(M_v)\simeq\Db(S^{[6]})\simeq\Db(M_w).
\]
The moduli space $M_v$ admits a universal family and is birational to $T^{[6]}$ for a K3 surface $T$ of degree $26$. The obstruction to a universal object on $M_w$ has order two. There is no K3 surface $T'$ for which $M_w$ is birational to $(T')^{[6]}$.
\end{proposition}

\begin{proof}
Choose a third generator $t$ of the algebraic Mukai lattice $N$ with $(v_1,t)=1$, $(v_2,t)=0$ and $t^2=-6$. Thus $v$ and $w$ have square ten and divisibilities one and two, respectively. Since $\Ku(X)\simeq\Db(S)$, Lemma~\ref{higher-lem:discs} and Proposition~\ref{higher-prop:conic} give the orders of the two obstruction classes. In particular $6\beta_v=6\beta_w=0$, and \cite[Theorem~1.5]{Zh} gives the displayed equivalences.

The isotropic class $u=v_1-v_2+t$ has $(u,v_1)=3$ and $(u,v_2)=-2$, so $(u,v)=-1$. By \cite[Proposition~5]{Add}, $M_v$ is birational to $T^{[6]}$ for a K3 surface $T$. To determine its degree, observe that the hyperbolic plane spanned by $u$ and $v+5u$ splits off from $N$. In the construction of $T$, its Picard lattice is the orthogonal complement of this plane and therefore has rank one and discriminant $26$. Since $(w,N)=2\Z$, the same proposition excludes such a birational model for $M_w$.
\end{proof}

The same isotropic class $u$ pairs to $-1$ with $(4j+1)v_1+(6j+2)v_2$ for every $j\geq0$. The class with the coefficients interchanged still has divisibility two. Thus the example recurs on $X$ in Hilbert orders $52j^2+32j+6$.

For a very general ordinary GM fourfold the algebraic Mukai lattice is generated by $v_1,v_2$, and $6\beta_{v_1+2v_2}=0$ there as well. Whether $\Db(M_{v_1+2v_2})$ is equivalent to $\Ku(X)^{[6]}$ at such a period remains open.

\bibliographystyle{alpha}
\bibliography{references}
\end{document}